\documentclass[11pt,reqno]{amsart}
\usepackage[letterpaper,margin=1.12in]{geometry}
\usepackage{mathtools,amssymb,booktabs,array}
\usepackage[T1]{fontenc}
\usepackage{lmodern}
\usepackage{microtype}
\usepackage{xcolor,needspace}
\makeatletter
\def\hyper@nopatch@bib{}
\makeatother
\usepackage{hyperref}
\definecolor{ManuscriptLink}{rgb}{0.10,0.22,0.42}
\hypersetup{
 	colorlinks=true,
    linkcolor=blue,     
    citecolor=blue,   
    urlcolor=blue,       
    filecolor=blue
}
\allowdisplaybreaks[1]
\newtheorem{theorem}{Theorem}[section]
\newtheorem{proposition}[theorem]{Proposition}
\newtheorem{lemma}[theorem]{Lemma}
\newtheorem{corollary}[theorem]{Corollary}
\theoremstyle{definition}

\newtheorem{remark}[theorem]{Remark}
\numberwithin{equation}{section}
\DeclareMathOperator{\ord}{ord}
\DeclareMathOperator{\Res}{Res}
\DeclareMathOperator{\Fix}{Fix}
\DeclareMathOperator{\rank}{rank}
\DeclareMathOperator{\tr}{tr}
\DeclareMathOperator{\im}{im}
\DeclareMathOperator{\codim}{codim}
\DeclareMathOperator{\Hom}{Hom}

\title[Bounded realizations and local nonconvexity]
  {Bounded realizations and local nonconvexity of totally geodesic submanifolds in Teichm\"uller spaces}

\author{Jinsong Liu and Xingsi Pu}

\address{(Jinsong Liu) State Key Laboratory of Mathematical Sciences, AMSS, Chinese Academy of Sciences, Beijing, 100190, China; School of Mathematical Sciences, University of Chinese Academy of Sciences, Beijing, 100049, China}
\email{liujsong@math.ac.cn}

\address{(Xingsi Pu) Mathematical Science Research Center, Chongqing University of Technology, Chongqing, 400054, China}

\email{puxs@cqut.edu.cn}

\begin{document}

\begin{abstract}
In this paper, we prove that every connected complete totally
geodesic complex submanifold of a Teichm\"uller space is
biholomorphic to a bounded domain. Moreover, if the complex
dimension of the submanifold is at least two, then no such domain
has a locally convex boundary point. In complex dimension two,
we show that up to biholomorphism there are exactly five such
submanifolds, namely the Teichm\"uller space of the five-punctured
sphere and the lifts of the three dihedral surfaces and the
Desboves locus.
\end{abstract}

\vspace*{-49pt}
\maketitle
\enlargethispage{-7pt}
\vspace*{7pt}

\section{Introduction}\label{sec:introduction}

Let \(\mathcal T_{g,n}\) be the Teichm\"uller space of a surface of genus \(g\) with \(n\) marked points, where \(2g-2+n>0\).
Recall that a complex submanifold \(N\) of \(\mathcal T_{g,n}\) is said to be \emph{totally geodesic} if for any two points of \(N\), the
Teichm\"uller geodesic segment joining them is contained in \(N\).
Throughout this paper, we assume that \(N\) is connected and complete.

Since the intrinsic distance on \(N\) coincides with the restriction of the Teichm\"uller distance, \(N\) is closed.
For any two distinct points of \(N\), the Teichm\"uller disk through them meets \(N\) along a geodesic segment.
By the identity theorem, the whole disk lies in \(N\). In particular,
if \(\dim_{\mathbb C}N=1\), then \(N\) is a Teichm\"uller disk.

For \(\dim_{\mathbb C}N\ge2\), Wright \cite{Wright} proved that the image of \(N\) in the moduli space \(\mathcal M_{g,n}\) is a closed algebraic subvariety.
Recently, Jia \cite{Jia} proved that if \(\dim_{\mathbb C}N\ge3\), then \(N\) can be obtained from a
Teichm\"uller space by a covering construction.

More precisely, let \(f:(X,D_X)\to(Y,D_Y)\) be a finite branched covering and denote by \(R_f\) the set of ramification points of \(f\).
We say that \(f\) is compatible with the markings if
\[
                       f^{-1}(D_Y)=D_X\cup R_f.
\]
In this case \(f\) induces a holomorphic isometric embedding of
\(\mathcal T(Y,D_Y)\) into \(\mathcal T(X,D_X)\) by pullback
\cite{BS}. Hence the image of any totally geodesic
submanifold under this embedding is also totally geodesic.

In complex dimension two, McMullen, Mukamel and Wright \cite{MMW} constructed the flex locus in \(\mathcal M_{1,3}\). By using dihedral coverings, Eskin, McMullen, Mukamel and Wright \cite{EMMW} obtained three totally geodesic surfaces, including the flex locus. We denote their lifts by
\[
     N_{6,3}\subset\mathcal T_{1,3},\qquad
     N_{8,4}\subset\mathcal T_{1,4},\qquad
     N_{10,5}\subset\mathcal T_{2,1},
\]
respectively, where \(N_{6,3}\) is a lift of the flex locus. Lam
\cite{Lam} constructed another totally geodesic
surface, the Desboves locus in \(\mathcal M_{3,4}\). Denote its
lift by \(N_{F_4}\).

\Needspace{7\baselineskip}
In this paper, we prove the following theorem.

\begin{theorem}\label{thm:classification}
Let \(N\) be a connected complete totally geodesic complex submanifold
of \(\mathcal T_{g,n}\) with \(\dim_{\mathbb C}N=2\). Then \(N\) is
biholomorphic to exactly one of the following surfaces
\[
                \mathcal T_{0,5},\quad N_{6,3},\quad N_{8,4},
                     \quad N_{10,5},\quad N_{F_4}.
\]
Moreover, \(N\) is obtained from the corresponding surface by a
covering construction compatible with the markings.
\end{theorem}

\begin{remark}
Recently, the same classification of two-dimensional totally geodesic submanifolds of Teichmüller spaces was obtained independently by Apisa and Jia \cite{AJ}.
\end{remark}

Here a lift means an irreducible component of the inverse
image in Teichm\"uller space. By Lemma~\ref{lem:choice-of-lift},
any two lifts of the same locus are biholomorphic, independently
of the ordering of the marked points.

By the Bers embedding \cite{Bers}, \(\mathcal T_{g,n}\) is
biholomorphic to a bounded domain in \(\mathbb C^{3g-3+n}\).
Arana-Herrera and Wright \cite[Question~10.3]{AHW} asked whether
every algebraic totally geodesic submanifold of Teichm\"uller
space is biholomorphic to a bounded domain.

\Needspace{5\baselineskip}
In complex dimension two, we have the following result.

\begin{theorem}\label{thm:bounded}
Each of the five surfaces in Theorem~\ref{thm:classification}
is biholomorphic to a bounded domain in \(\mathbb C^2\).
\end{theorem}

Combining Theorems~\ref{thm:classification} and~\ref{thm:bounded}
with Jia's result and the Bers embedding, we give an affirmative
answer to the above question.

\Needspace{4\baselineskip}
\begin{corollary}\label{cor:all-dimensions}
Suppose that \(N\) is a connected complete totally geodesic complex
submanifold of \(\mathcal T_{g,n}\) of complex dimension \(d\).
Then there exists a bounded domain in \(\mathbb C^d\) biholomorphic to \(N\).
\end{corollary}

One may ask whether a bounded realization \(D\) of \(N\) can be
convex near a boundary point. Recall that \(p\in\partial D\) is
called a \emph{locally convex boundary point} of \(D\) if there
exists an open ball \(U\) centered at \(p\) such that \(D\cap U\)
is convex.

We first consider the case \(N=\mathcal T_{g,n}\), where
\(3g-3+n\ge2\). In \cite{PW}, Pu and Wang proved that
\(D\) cannot be locally convexifiable at a local holomorphic peak
point. In joint work with L.~Wang \cite{LPW}, we proved that
\(D\) has no locally convex boundary point in complex dimension
two. In higher dimensions, we obtained the same conclusion
under the assumption that \(\partial D\) is of class \(C^2\)
near the point. Recently, in joint work with L.~Kuai and
L.~Wang \cite{KLPW}, we removed this assumption.

We now consider the surfaces in Theorem~\ref{thm:classification}.

\Needspace{5\baselineskip}
\begin{theorem}\label{thm:local}
Let \(D\subset\mathbb C^2\) be a bounded domain biholomorphic to
a connected complete totally geodesic complex surface in
\(\mathcal T_{g,n}\). Then \(D\) has no locally convex boundary point.
\end{theorem}

For \(\dim_{\mathbb C}N\ge3\), the result follows from
\cite{Jia} and \cite{KLPW}. Hence we have the following corollary.

\Needspace{5\baselineskip}
\begin{corollary}\label{cor:local}
Let \(N\) be a connected complete totally geodesic complex
submanifold of \(\mathcal T_{g,n}\) of complex dimension \(d\ge2\).
If \(D\subset\mathbb C^d\) is a bounded domain biholomorphic to
\(N\), then \(D\) has no locally convex boundary point.
\end{corollary}

In order to prove Theorem~\ref{thm:classification}, let \(X\) be
a general point of a totally geodesic surface \(N\). The quadratic
differentials generating Teichm\"uller disks in \(N\) through \(X\),
together with zero, form a two-dimensional space \(Q_XN\). Let \(q_0,q_1\)
be a basis of \(Q_XN\) and set
\[
                   h=\frac{q_1}{q_0}:X\longrightarrow\mathbb P^1.
\]
Denote the local inverse branches of \(h\) by \(u_i\) and write
\(u_i^*q_0=a_i(y)^2\,dy^2\). If \(q_k=f^*\eta_k\), \(k=0,1\),
then \(h=(\eta_1/\eta_0)\circ f\). Hence \(a_i^2=a_j^2\)
whenever \(f\circ u_i=f\circ u_j\).

Now we put the \(i\)-th and \(j\)-th sheets in the same class
if \(a_i/a_j\) is constant. We first show that the trace \(h_*q_0\)
does not vanish identically. It then follows from transitivity that \(a_i^2=a_j^2\)
on each class. Identifying the sheets in each class gives a covering \(f:X\to Y\).
In case there is only one class, \(Y\) is a sphere with five marked points.

Otherwise, we vary the branch values to show that at a finite
point the local monodromy of the square roots is either trivial
or a reflection. Put \(r=\dim_{\mathbb C}\operatorname{span}\{a_i\}\).
For \(r=2\), we count the fixed sheets of each reflection
according to their signs. This gives the three dihedral surfaces.
For \(r\ge3\), the reflections generate \(W(F_4)\). In this case,
the fibers of the induced map \(Y\to\mathbb P^1\) determine
both the plane quartic and its four marked points.

We show that the \(L^1\)-norm on \(Q_XN\) determines the order of
the projective monodromy group. For the five surfaces in
Theorem~\ref{thm:classification}, the corresponding orders are \(1,6,8,10\)
and \(576\), respectively. Hence no two of these surfaces are biholomorphic.

For \(m=3,4,5\), the periods of abelian differentials give a holomorphic
map \(p:N_{2m,m}\to\Delta\), where \(\Delta\) is the unit disk. Through each
point of \(N_{2m,m}\) we choose a Teichm\"uller disk which \(p\) maps
biholomorphically onto \(\Delta\). Any two disks so obtained are either disjoint
or identical. A bounded realization then follows from Chirka's result on holomorphic
motions and the Koebe one-quarter theorem. For \(N_{F_4}\), we use simultaneous uniformization of
a family of nine-punctured elliptic curves over the three-punctured sphere.

To prove Theorem~\ref{thm:local}, we use the fact that the cotangent norm also
determines the finite signed branch values up to a M\"obius transformation.
We fix three of these values and show that the map given by the
remaining ones has rank two at a general point. Hence such a
point is isolated in its automorphism orbit. On the other hand,
local convexity at a boundary point would imply that every
point of the domain is an accumulation point of its orbit.

The paper is organized as follows. In Section~\ref{sec:prelim}
we recall some definitions and preliminary results. In
Sections~\ref{sec:pencil} and~\ref{sec:reduced} we construct
the covering \(f\) and study the local monodromy. We consider
the cases \(r=2\) and \(r\ge3\) in Sections~\ref{sec:dihedral}
and~\ref{sec:desboves}, respectively. In Section~\ref{sec:global}
we complete the proof of Theorem~\ref{thm:classification}.
The proofs of Theorems~\ref{thm:bounded} and~\ref{thm:local}
and their corollaries are given in Section~\ref{sec:bounded}.

\Needspace{10\baselineskip}
\section{Preliminaries}\label{sec:prelim}

\subsection{Teichm\"uller disks and cotangent spaces}\label{subsec:disks}

Let \(N\) be as in Theorem~\ref{thm:classification}. Denote by
\(d_T\) the Teichm\"uller distance and by \(k_N\) the Kobayashi
distance on \(N\). For any two distinct points \(X,Y\in N\),
let \(\varphi:\Delta\to\mathcal T_{g,n}\) be a Teichm\"uller
disk with \(\varphi(0)=X\) and \(\varphi(t)=Y\). As observed
in the introduction, \(\varphi(\Delta)\subset N\). By
Royden's theorem \cite[Chapter~7, Theorem~2]{Gardiner} and the
distance decreasing property applied to
\[
                 \Delta\longrightarrow N\longrightarrow\mathcal T_{g,n},
\]
we have
\[
 d_T(X,Y)=k_{\mathcal T_{g,n}}(X,Y)
       \le k_N(X,Y)\le k_\Delta(0,t)=d_T(X,Y).
\]
Thus \(k_N=d_T|_{N\times N}\). Fix \(X\in N\). Since the
Teichm\"uller geodesic segment joining \(X\) to \(Y\) depends
continuously on \(Y\), these segments give a contraction of
\(N\) to \(X\).

For \(X\in N\), denote by \(D_X\) the sum of its marked points.
We also use \(D_X\) to denote the set of these points. Put
\[
 L_X=K_X^{\otimes 2}(D_X),\qquad Q(X,D_X)=H^0(X,L_X).
\]
We identify \(T_X^*\mathcal T_{g,n}\) with \(Q(X,D_X)\)
endowed with the norm \(\|q\|_1=\int_X|q|\). For a tangent vector \(v\) represented
by a Beltrami differential \(\mu\), the pairing is given by
\(\langle v,q\rangle=\int_X\mu q\).

For \(0\ne q\in Q(X,D_X)\), the Beltrami differentials
\(t\bar q/|q|\), \(t\in\Delta\), determine a Teichm\"uller disk
\(\Delta_q\) through \(X\). In a natural coordinate \(z\) of
\(q\), the corresponding deformation is \(z\mapsto z+t\bar z\).
Recall that
\[
     Q_XN=\{q\in Q(X,D_X)\setminus\{0\}:\Delta_q\subset N\}
                  \cup\{0\}.
\]
By Benirschke and Serv\'an \cite[Proposition~3.1 and Corollary~3.2]{BS},
\(QN\) is a holomorphic vector bundle of rank two and the restriction
of \(Q_XN\) to \(T_XN\) gives an isometry onto \(T_X^*N\).

Write \(V=Q_XN\). For any \(q\in Q(X,D_X)\), there exists a unique
\(P_Xq\in V\) such that
\[
       \langle v,P_Xq\rangle=\langle v,q\rangle,\qquad v\in T_XN.
\]
Since the norm of \(q|_{T_XN}\) is the quotient norm, we obtain
a complex linear projection
\[
 P_X:Q(X,D_X)\longrightarrow V,\qquad \|P_Xq\|_1\leq\|q\|_1.
\]

Let \(F:N\to N'\) be a biholomorphism between two such
surfaces. Since \(F\) preserves the Kobayashi distance, it
preserves the induced Teichm\"uller norm. Hence
\((dF_X)^*:Q_{F(X)}N'\to Q_XN\) is a complex linear
\(L^1\)-isometry.

\Needspace{7\baselineskip}
\subsection{Pullbacks and traces}\label{subsec:pullbacks}

Let \(f:X\to Y\) be a branched covering of degree \(d\) between
compact Riemann surfaces. Let \(p\in X\) and write \(y=u^e\)
in local coordinates at \(p\) and \(f(p)\). If
\(\eta=\varphi(y)\,dy^2\) and \(\ord_0\varphi=k\), then
\(f^*\eta=e^2u^{2e-2}\varphi(u^e)\,du^2\). Thus
\begin{equation}\label{eq:pullback-order}
              \ord_p(f^*\eta)=ek+2e-2=e(k+2)-2.
\end{equation}
In particular, if \(\eta\) has a simple pole at \(f(p)\), then
\(f^*\eta\) has a simple pole at \(p\) for \(e=1\). For \(e\ge2\)
it is holomorphic at \(p\) of order \(e-2\).

Recall that the trace \(f_*q\) of a quadratic differential \(q\)
on \(X\) is given by \(\sum_{i=1}^d u_i^*q\), where the \(u_i\)'s
are the local inverses of \(f\). In particular, \(f_*f^*\eta=d\eta\).
Also, by a change of variables, \(\|f^*\eta\|_1=d\|\eta\|_1\).

We will use the following observation in Section~\ref{subsec:covering}.
Write \(q=\sum_{j\ge-1}c_j u^j\,du^2\) near \(p\). As
\(du/u=dy/(ey)\), the sum over the \(e\) branches near \(p\) is
\begin{equation}\label{eq:trace-local}
 \frac{dy^2}{e^2y^2}\sum_{j\ge-1}c_j\sum_{u^e=y}u^{j+2}
       =\frac1e\sum_{k\ge1}c_{ek-2}\,y^{k-2}\,dy^2.
\end{equation}
In particular, the polar term coming from \(p\) is
\(c_{e-2}\,dy^2/(ey)\).

For \(0\ne q\in Q(X,D_X)\), analytic continuation of
\(\sqrt q\) around \(p\) changes its sign if and only if
\(\ord_p q\) is odd. The corresponding double cover
\(\pi:\widehat X\to X\) is called the \emph{orientation cover}
of \(q\). Then \(\pi^*q=\omega^2\) for a holomorphic one-form
\(\omega\) on \(\widehat X\). If \(q\) is a square, we take
\(\widehat X=X\) and \(\pi=\operatorname{id}_X\).

\Needspace{10\baselineskip}
\subsection{Lifts to Teichm\"uller space}\label{subsec:lifts}

Denote by \(\rho:\mathcal T_{g,n}\to\mathcal M_{g,n}\) the
natural projection. If the marked points are unordered, we
allow the mapping classes to permute them.

\Needspace{6\baselineskip}
\begin{lemma}\label{lem:choice-of-lift}
Let \(Z\) be a closed irreducible algebraic subvariety of
\(\mathcal M_{g,n}\). Then any two irreducible components of
\(\rho^{-1}(Z)\) differ by a mapping class. Moreover, there
exists a smooth dense Zariski open subset \(Z^\circ\) of \(Z\)
such that for any lift \(M\) of \(Z\),
\[
          \rho:M\cap\rho^{-1}(Z^\circ)\longrightarrow Z^\circ
\]
is a covering map. The stabilizer of \(M\) acts transitively
on each fiber.
\end{lemma}

\begin{proof}
Take a torsion-free subgroup of finite index given by a level
structure and write
\[
       \mathcal T_{g,n}\longrightarrow\mathcal M'
                     \xrightarrow{\ \nu\ }\mathcal M_{g,n}.
\]
Here the first map is a covering and \(\nu\) is finite. Thus
we can take a connected dense Zariski open subset \(Z^\circ\)
of the regular part of \(Z\) such that
\(\nu^{-1}(Z^\circ)_{\mathrm{red}}\to Z^\circ\) is \'etale.
It follows that \(\rho^{-1}(Z^\circ)\) is smooth and covers
\(Z^\circ\).

Since \(\rho\) is locally a quotient by a finite group, each
lift \(M\) has dimension \(\dim Z\). Hence \(M\) meets
\(\rho^{-1}(Z^\circ)\) in a nonempty union of connected
components, each of which covers \(Z^\circ\).

Now let \(M_1,M_2\) be two lifts and take \(X_i\in M_i\) with
\(\rho(X_1)=\rho(X_2)\in Z^\circ\). There exists a mapping
class \(\gamma\) such that \(\gamma X_1=X_2\). As \(X_2\)
belongs to only one irreducible component of \(\rho^{-1}(Z)\),
we have \(\gamma M_1=M_2\). Taking \(M_1=M_2\), we get the
last assertion.
\end{proof}

\Needspace{10\baselineskip}
\section{A pencil of quadratic differentials}\label{sec:pencil}

Let \(X\) be a general point of \(N\). We use the notation
\(V=Q_XN\) and \(P_X:Q(X,D_X)\to V\) of
Section~\ref{subsec:disks}.

\subsection{The trace and the projection}

Let \(q_0,q_1\) be a local holomorphic frame of \(QN\). Denote by
\(F\) the common part of the zero divisors of \(q_0,q_1\) as
sections of \(L_X\). Thus \(F\) is the fixed divisor of the
pencil \(\mathbb P(V)\). For convenience we also call \(V\) a pencil.

A marked point \(p\) is called \emph{effective} if some
\(q\in V\) has a pole at \(p\), i.e., \(p\notin\operatorname{supp} F\).

Let \(h=q_1/q_0:X\to\mathbb P^1\) and \(b=\deg h\). Removing
\(F\) from the zero divisor of \(q_1-yq_0\), we get the fiber
\(h^*(y)\) for any \(y\in\mathbb C\). Hence
\begin{equation}\label{eq:degree}
 h^*\mathcal O_{\mathbb P^1}(1)\simeq L_X(-F),\qquad
 b=4g(X)-4+\deg D_X-\deg F.
\end{equation}
Choosing \(q_0\) in general position, we may assume that
\(h^{-1}(\infty)\) consists of \(b\) distinct points outside
\(\operatorname{supp}F\cup D_X\). These are the simple moving
zeros of \(q_0\). Moreover, \(q_0\) has a simple pole at each
effective marked point.

Let \(X\) vary in a small simply connected neighborhood of a
general point of \(N\). We may assume that the points of \(F\)
vary holomorphically and their multiplicities are constant.
Cancelling the common factors of \(q_0\) and \(q_1\), we see
that \(h\) varies holomorphically.

Denote by \(B_h\) the set of branch values of \(h\). Shrinking
the neighborhood if necessary, we may write
\[
       B_h\cup h(D_X\cup\operatorname{supp} F)=\{y_1,\ldots,y_l\},
\]
where the \(y_j\)'s are distinct holomorphic functions of \(X\).
Near a point of local degree \(e\) over \(y_j\), the map is
given by \(y=y_j+u^e\). Outside small disjoint disks about the
\(y_j\)'s the monodromy of \(h\) is constant. As in
\cite[Appendix~A]{Jia}, we can thus take the Galois closure
of \(h\) in the family. The same holds for \(h\circ\pi\),
where \(\pi\) is the orientation cover of \(q_0\).

\Needspace{4\baselineskip}
\begin{lemma}\label{lem:trace}
At a general point \(X\) of \(N\), the map \(h_*|_V\) is
injective. In particular, \(h_*q_0\ne0\).
\end{lemma}

\begin{proof}
Put \(A=B_h\cup h(D_X)\). Marking \(A\) on \(\mathbb P^1\)
and \(h^{-1}(A)\) on \(X\), we obtain a family of coverings
of a fixed topological type.

Let \(q\in V\) with \(h_*q=0\). For any \(v\in T_XN\), let
\(\mu\) represent the corresponding variation of
\((\mathbb P^1,A)\). Then \(h^*\mu\) represents \(v\) after
forgetting the additional marked points. Since \(q\) is
holomorphic at these points, by \cite[(2.6)]{Jia} we have
\[
 \langle v,q\rangle=\int_X (h^*\mu)q
                    =\int_{\mathbb P^1}\mu\,h_*q=0.
\]
It follows from \(V\simeq T_X^*N\) that \(q=0\).
\end{proof}

A regular value \(y\) of \(h\) is said to be \emph{ordinary} if
the points of \(h^{-1}(y)\) are unmarked and \(q_0\) is regular
and nonzero at each of them. On a disk of ordinary values we write
\[
             q_0=a_i^2\,dy^2,\qquad q=\psi_i\,dy^2
\]
on the \(i\)-th inverse branch, where \(q\in Q(X,D_X)\).
Choose the signs of the square roots and put
\[
 a=(a_i)_{i=1}^b,\qquad c_q=(\psi_i/a_i)_{i=1}^b,\qquad
 u_q=(P_Xq)/q_0.
\]
Note that \(u_q\) is an affine function of \(y\). As
\(\int_X |q/q_0|\,|q_0|=\|q\|_1\), the projection
\(q/q_0\mapsto u_q\) onto \(\operatorname{span}\{1,h\}\)
is contractive in \(L^1(X,|q_0|)\). Applying
\cite[Lemma~2.6]{Jia}, for any Borel set \(A\) in the above
disk we have
\[
       \int_{h^{-1}(A)}(q/q_0-u_q)|q_0|=0.
\]
On the \(i\)-th sheet the density of the integrand with respect
to the area in the \(y\)-plane is
\((\psi_i/a_i-u_qa_i)\overline{a_i}\). As \(A\) is arbitrary,
the sum of these continuous functions vanishes identically, i.e.,
\begin{equation}\label{eq:projection}
 u_q(y)=\frac{\langle c_q(y),a(y)\rangle}
                 {\langle a(y),a(y)\rangle},\qquad
 \langle v,w\rangle=\sum_i v_i\overline{w_i}.
\end{equation}
Polarizing the above equality, we get
\[
             \langle c_q(y)-u_q(y)a(y),a(w)\rangle=0.
\]
Here \(y,w\) are any two points of the disk.

Let \(S=\operatorname{span}_{\mathbb C}\{a(w):w\text{ lies in the disk}\}\)
and \(r=\dim S\). Since any linear relation among the \(a_i\)
with constant coefficients is preserved under analytic continuation,
the signed permutations act on \(S\). We call this action the
\emph{square-root representation}.

\subsection{Holomorphic differentials}

Choose an orthonormal basis of \(\overline S\) and denote by
\(U\) the \(b\times r\) matrix with these basis vectors as columns.
Then \(a=\overline Ux\) for some \(x\). Set
\(W=H^0(X,K_X(-F))\). For any \(\eta\in W\), write
\(\eta=\eta_i\,dy\) on the \(i\)-th inverse branch of \(h\) and let
\[
 B_\eta=(\eta_i/a_i)_{i=1}^b,\qquad
 t_\eta=U^*B_\eta,\qquad B=\{t_\eta:\eta\in W\}.
\]
Here \(T\) and \(*\) denote the transpose and the Hermitian
adjoint, respectively. Note that \(a^TB_\eta=x^Tt_\eta\).
Since \(a\) and \(B_\eta\) undergo the same signed permutation
and both \(S\) and \(\overline S\) are invariant, the actions
on \(x\) and \(t_\eta\) are dual to each other.

Let \(Z\) be the Galois closure of the map to \(\mathbb P^1\)
obtained by composing the canonical double cover of \(q_0\)
with \(h\). All the above functions are single-valued on \(Z\).
We divide orders on \(Z\) by the local degree over \(y_j\)
when computing orders in \(y-y_j\).

\Needspace{4\baselineskip}
\begin{lemma}\label{lem:orders}
Suppose that \(y-y_j=u^e\) near a point of \(X\) over a finite
value \(y_j\). On each corresponding branch,
\begin{equation}\label{eq:orders}
 \ord_{y-y_j}a_i=\frac{\ord_u q_0+2}{2e}-1>-1,\qquad
 \ord_{y-y_j}B_{\eta,i}
 =\frac{\ord_u\eta-\tfrac12\ord_u q_0}{e}\ge0.
\end{equation}
At infinity, \(a=O(y^{-5/2})\) and \(B_\eta,t_\eta=O(y^{1/2})\).
\end{lemma}

\begin{proof}
The two equalities follow from \(dy=eu^{e-1}\,du\). Here the
orders in \(u\) are those of the coefficients of the differentials.
At the point in question the order of \(q_0\) as a section of \(L_X\)
is the multiplicity of \(F\), and \(\eta\) vanishes along \(F\).
This gives the two inequalities. Since \(q_0\) has a simple zero
at each point over infinity, writing \(q_0\) in the coordinate
\(1/y\) gives \(a_i=O(y^{-5/2})\). As \(\eta_i=O(y^{-2})\),
we get the desired estimates for \(B_\eta\) and \(t_\eta\).
\end{proof}

\Needspace{4\baselineskip}
\begin{lemma}\label{lem:ann}
For any ordinary value \(y\) of \(h\), set
\(B_W(y)=\{B_\eta(y):\eta\in W\}\). Then we have
\[
 U\ker x(y)^T\subseteq B_W(y)
 =\{v\in\mathbb C^b:c_q(y)^Tv=0\text{ for all }q\in Q(X,D_X)\}.
\]
In particular,
\begin{equation}\label{eq:rank-bound}
                 r\leq 1+h^0(X,K_X(-F)).
\end{equation}
Moreover, the map \(\sigma\mapsto\sigma(y)\) is an isomorphism
of \(B\) onto \(\ker x(y)^T\), and hence \(\dim B=r-1\).
For any \(\sigma\in B\), there is a unique \(\eta\in W\)
such that \(U\sigma=B_\eta\) identically.
\end{lemma}

\begin{proof}
Let \(E_y=h^*(y)\). As a section of \(L_X\), \(q_1-yq_0\)
has zero divisor \(F+E_y\). Since \(\eta\in W\) vanishes along
\(F\), for any \(q\in Q(X,D_X)\) the poles of
\(q\eta/(q_1-yq_0)\) lie in \(E_y\). Applying the residue theorem,
we have
\[
 0=\sum_{p\in E_y}\Res_p\frac{q\eta}{q_1-yq_0}
   =\sum_{i=1}^b\frac{\psi_i(y)\eta_i(y)}{a_i(y)^2}
   =c_q(y)^TB_\eta(y).
\]

To get the equality for \(B_W(y)\), we compare dimensions. Since
all the \(a_i(y)\) are nonzero, the map \(q\mapsto c_q(y)\) has
the same rank as the restriction to \(E_y\). Note that
\(H^1(X,L_X)=0\) and \(L_X(-E_y)\simeq\mathcal O_X(F)\).
By the restriction sequence and Serre duality, we have
\[
 \codim\{c_q(y):q\in Q(X,D_X)\}
       =h^1(X,\mathcal O_X(F))=\dim W.
\]
On the other hand, by \eqref{eq:degree},
\(b-\deg K_X(-F)=2g(X)-2+\deg D_X>0\).
Hence an element of \(W\) vanishing on \(E_y\) vanishes identically.
It follows that \(\dim B_W(y)=\dim W\), which gives the equality.

Polarizing \eqref{eq:projection}, we have
\(c_q(y)^TU=u_q(y)x(y)^T\). This gives
\(U\ker x(y)^T\subseteq B_W(y)\) and hence \eqref{eq:rank-bound}.
On the other hand, taking \(q=q_0\) in the residue formula,
we obtain \(x(y)^Tt_\eta(y)=a(y)^TB_\eta(y)=0\).
Since \(U^*U=I_r\), it follows that
\[
      \ker x(y)^T=U^*B_W(y)=\{\sigma(y):\sigma\in B\}.
\]

We claim that the evaluation map at \(y\) is one-to-one on
\[
             \mathcal E=UB+\{B_\eta:\eta\in W\}.
\]
Let \(s\in\mathcal E\) with \(s(y)=0\). The two summands undergo
the same signed permutation. Hence \(s\) vanishes on the whole
fiber over \(y\). As \(y\) is ordinary, by Lemma~\ref{lem:orders}
\(s(w)/(w-y)\) is holomorphic on \(Z\) and zero over \(\infty\).
By compactness, \(s=0\).

Thus \(\sigma\mapsto\sigma(y)\) is one-to-one on \(B\).
For \(\sigma\in B\), we have \(U\sigma(y)\in B_W(y)\). Choose the
unique \(\eta\in W\) with \(B_\eta(y)=U\sigma(y)\). By the above
claim, \(B_\eta=U\sigma\) on \(Z\).
\end{proof}

\subsection{The square-root representation}

\Needspace{5\baselineskip}
\begin{lemma}\label{lem:real}
The monodromy matrices of the square-root representation are
real orthogonal with respect to some orthonormal basis.
Moreover, the representation is irreducible over \(\mathbb C\).
\end{lemma}

\begin{proof}
Denote by \(A\) the orthogonal projection onto an invariant
subspace of the dual representation. The orthogonal complement
is also invariant. Thus \(A\) commutes with the monodromy and
for \(t\in B\), \(x^TAt\) is single-valued. By Lemma~\ref{lem:orders},
its order at any finite point is greater than \(-1\). Hence it
is entire. As \(x^TAt=O(y^{-2})\) at infinity, \(x^TAt\equiv0\).

By Lemma~\ref{lem:ann}, \(A\) maps \(\ker x(y)^T\) into itself
for any ordinary value \(y\). Hence \(x(y)\) is an eigenvector
of \(A^T\). The eigenvalue is either \(0\) or \(1\) and is
constant on the disk by continuity.
As the \(x(y)\)'s span \(\mathbb C^r\), the projection \(A\)
is either zero or the identity. This proves irreducibility.

By the Takagi factorization we may choose the columns of \(U\)
so that \(D=U^TU\) is diagonal with nonnegative entries. Put
\[
                   Q(t)=t^TDt=\sum_{i=1}^b(Ut)_i^2.
\]
Since \(D\) is real and \(a=\overline Ux\), by Lemma~\ref{lem:trace}
we have \(Q(x)\,dy^2=h_*q_0\ne0\). In particular, \(D\ne0\).

Let \(R\) be a monodromy matrix of the dual representation.
As \(URt\) is obtained from \(Ut\) by a signed permutation,
\(Q(Rt)=Q(t)\). Thus \(R^TDR=D\). By unitarity,
\[
               DR=\overline R D,\qquad D^2R=RD^2.
\]
Hence every eigenspace of \(D^2\) is invariant. By irreducibility
\(D=cI_r\) for some \(c>0\). It follows that \(R=\overline R\),
which gives the desired basis also for the original representation.
\end{proof}

In the following, let \(\ell_i\) be the \(i\)-th row of \(U\) in
the above coordinates. For any vector \(v\), set
\(v^{\odot3}=(v_i^3)_i\).

\Needspace{4\baselineskip}
\begin{lemma}\label{lem:cubic}
The quadratic forms \(\ell_1^2,\ldots,\ell_b^2\) span the space
of all quadratic forms on \(\mathbb C^r\). In particular,
\(b\geq\binom{r+1}{2}\).
\end{lemma}

\begin{proof}
For \(t\in\mathbb C^r\), put \(\Psi(t)=U^*(Ut)^{\odot3}\).
We first prove that \(\Psi(t)=C(t)t\), where \(C\) is a
homogeneous quadratic polynomial.

Let \(y\) be an ordinary value and \(t\in\ker x(y)^T\).
By Lemma~\ref{lem:ann}, we can write \(Ut=B_\eta(y)\) for
some \(\eta\in W\). Taking \(q=\eta^2\) in the same lemma gives
\[
 x(y)^T\Psi(t)
    =\sum_{i=1}^b\frac{\eta_i(y)^3}{a_i(y)^2}
    =c_{\eta^2}(y)^TB_\eta(y)=0.
\]
Thus \(x^T\Psi(t)\), as a polynomial in \(t\), vanishes on
the hyperplane \(x^Tt=0\). By polynomial division,
\[
                     x^T\Psi(t)=(x^Tt)C_y(t),
\]
where the coefficients of \(C_y\) are meromorphic on \(Z\).

Suppose that \(C_y\) has a pole at some point of \(Z\). Take a
local coordinate \(z\) centered at this point and write
\(x=z^k(v+O(z))\), \(v\ne0\). If the leading term of \(C_y\)
is \(z^{-m}P(t)\), where \(m>0\) and \(P\ne0\), comparison of the
coefficients of \(z^{k-m}\) gives \((v^Tt)P(t)=0\), a contradiction.

By compactness, \(C_y=C\) is independent of \(y\). Since the
\(x(y)\)'s span \(\mathbb C^r\), we get \(\Psi(t)=C(t)t\).
Differentiating with respect to \(t\), we have
\[
 3U^*\operatorname{diag}\bigl(\ell_i(t)^2\bigr)U
             = C(t)I_r+t\nabla C(t)^T.
\]
By transitivity and \(U^*U=I_r\), we have \(\|\ell_i\|^2=r/b\).
Taking traces gives \((r+2)C(t)=3rQ(t)/b\). Hence
\(C(t)=\mu t^Tt\) with \(\mu\ne0\) by Lemma~\ref{lem:real}.
Since \(C\) and all entries on the left are linear combinations
of the \(\ell_i^2\), so are all entries of
\(t\nabla C(t)^T=2\mu tt^T\).
\end{proof}

\subsection{Local orders and the number of branch values}

In the following, we assume that \(r\ge2\). Let \(M_j\) be the
local monodromy of the dual representation at a finite point \(y_j\).
Write \(M_j=\exp(2\pi i A_j)\), where \(A_j\) is diagonalizable
with eigenvalues in \([0,1)\). Note that a pair of conjugate nonreal
eigenvalues of \(M_j\) contributes \(1\) to \(\tr A_j\), while
each eigenvalue \(-1\) contributes \(1/2\). Therefore
\[
             2\tr A_j=\codim\Fix(M_j).
\]
We use the local coordinate \(z=y-y_j\) and compute the order of
a vector by taking the least order of its components in a flat frame.

\Needspace{4\baselineskip}
\begin{lemma}\label{lem:small-order}
Every nonzero \(t\in B\) has order less than \(1/2\) at each
finite value in a flat frame.
\end{lemma}

\begin{proof}
Suppose that \(t\) has order at least \(1/2\) at \(y_j\).
Then \(t/\sqrt{y-y_j}\) is holomorphic on a finite cover of \(Z\),
also at the points over infinity by Lemma~\ref{lem:orders}.
By compactness, \(t=\sqrt{y-y_j}\,c\) for some constant vector \(c\).
By Lemma~\ref{lem:ann}, \(x(y)^Tc=0\) for every ordinary \(y\).
This gives \(c=0\) since the \(x(y)\) span \(\mathbb C^r\),
contrary to \(t\ne0\).
\end{proof}

\Needspace{4\baselineskip}
\begin{lemma}\label{lem:normalized}
Let \(\sigma\in B\) and \(z=y-y_j\). In a neighborhood of a
finite value \(y_j\), we can write
\begin{equation}\label{eq:normalized-pair}
      \sigma=z^{A_j}T_{j,\sigma}(z),\qquad x=z^{-A_j^T}X_j(z)
\end{equation}
where \(T_{j,\sigma}\) and \(X_j\) are holomorphic at \(0\).
At infinity we have
\[
 \sigma=y^{1/2}(T_{\infty,\sigma}+O(y^{-1})),\qquad
 x=y^{-5/2}(x_\infty+O(y^{-1})).
\]
Both maps \(\sigma\mapsto T_{j,\sigma}(0)\) and
\(\sigma\mapsto T_{\infty,\sigma}\) are injective. Moreover,
\(X_j(0)\ne0\) and \(x_\infty\ne0\).
\end{lemma}

\begin{proof}
Note that \(z^{-A_j}\sigma\) and \(z^{A_j^T}x\) are single-valued.
Since the eigenvalues of \(A_j\) belong to \([0,1)\), it follows
from Lemma~\ref{lem:orders} that both have order greater than
\(-1\). Thus they are holomorphic at \(0\). Similarly, using
\(M_\infty=-I_r\), we get the expansions at infinity. As \(q_0\)
has a simple zero on each sheet over infinity, \(x_\infty\ne0\).

If \(T_{j,\sigma}(0)=0\), then \(\sigma\) has order at least one.
By Lemma~\ref{lem:small-order}, \(\sigma=0\). If
\(T_{\infty,\sigma}=0\), then \(\sigma\) is holomorphic on \(Z\)
and vanishes over infinity. Hence \(\sigma=0\).

Suppose that \(X_j(0)=0\). Since all the exponents of \(A_j\) are
less than one, \(x\) and hence all the \(a_i\) tend to zero.
Let \(p\) be a point of local degree \(e\) over \(y_j\) and put
\(k=\ord_pq_0\). By \eqref{eq:orders}, \(k>2e-2\).
For \(\eta\in W\), we have \(\ord_p\eta\ge F_p\ge k\). Thus on
each sheet over \(p\),
\[
    \ord_z B_{\eta,i}=\frac{\ord_p\eta-k/2}{e}
               \ge\frac{2e-1}{2e}\ge\frac12.
\]
It follows that every \(t_\eta=U^*B_\eta\) has order at least
\(1/2\). This contradicts Lemma~\ref{lem:small-order}, since
\(\dim B=r-1>0\).
\end{proof}

\Needspace{4\baselineskip}
\begin{lemma}\label{lem:budget}
Each nonidentity \(M_j\) is either a reflection
or a rotation of a real two-plane through an angle different from
\(0\) and \(\pi\), fixing the orthogonal complement. If \(s\) and
\(t\) are the respective numbers of reflections and rotations, then
\begin{equation}\label{eq:budget}
                           s+2t=r+4.
\end{equation}
\end{lemma}

\begin{proof}
By Lemma~\ref{lem:small-order}, the projection of
\(T_{j,\sigma}(0)\) onto the sum of the eigenspaces with exponents
less than \(1/2\) determines \(\sigma\in B\).
Since \(\dim B=r-1\), at most one exponent, counted with
multiplicity, is at least \(1/2\). The first assertion follows
since the nonreal eigenvalues of \(M_j\) occur in conjugate pairs.

Choose a basis \(\sigma_1,\ldots,\sigma_{r-1}\) of \(B\).
Define the column \(p\) by
\[
              p^Tv=\det[\sigma_1,\ldots,\sigma_{r-1},v].
\]
By Lemma~\ref{lem:ann}, \(p=\varphi x\) at ordinary values.
Under continuation with dual monodromy \(M\), the columns \(p\)
and \(x\) transform by \((\det M)M^{-T}\) and \(M^{-T}\),
respectively. Hence \(\varphi^2\) is single-valued.

At \(y_j\), let \(p_j\) be the cofactor column formed in the same
way from \(T_{j,\sigma_1},\ldots,T_{j,\sigma_{r-1}}\).
By \eqref{eq:normalized-pair},
\[
       p=z^{\tr A_j}z^{-A_j^T}p_j(z),\qquad
       x=z^{-A_j^T}X_j(z).
\]
Both \(p_j(0)\) and \(X_j(0)\) are nonzero by
Lemma~\ref{lem:normalized}. Thus \(\ord_{y_j}\varphi^2=2\tr A_j\).
At infinity the leading powers of \(p\) and \(x\) are
\(y^{(r-1)/2}\) and \(y^{-5/2}\), respectively. Hence
\(\varphi^2\) has a pole of order \(r+4\) at infinity and is
holomorphic elsewhere. Counting its zeros on \(\mathbb P^1\)
gives \(s+2t=\sum_j2\tr A_j=r+4\).
\end{proof}

\Needspace{9\baselineskip}

\section{The reduced pencil}\label{sec:reduced}

We first write \(V\) as the pullback of a pencil \(V_Y\) on a
marked curve \(Y\) such that the square-root coefficients of
\(V_Y\) are pairwise nonproportional.

\subsection{Descent of the pencil}\label{subsec:descent}

Recall that \(\ell_i\) is the \(i\)-th row of \(U\) and
\(a_i=\overline{\ell_i}x\). We call \([\ell_i]\) the \(i\)-th
\emph{projective row}. Since the \(x(y)\) span \(\mathbb C^r\),
\([\ell_i]=[\ell_j]\) if and only if \(a_i/a_j\) is constant on
a disk of ordinary values.

A point \(y\) is called a \emph{signed branch value} if the local
monodromy at \(y\) acts nontrivially on \(S\).
\Needspace{4\baselineskip}
\begin{lemma}\label{lem:factor-pencil}
Identify two sheets of \(h\) if their projective rows coincide.
Then, locally at a general point of \(N\), we have a holomorphic
family of factorizations
\[
           X\xrightarrow{\,f\,}Y\xrightarrow{\,h_Y\,}\mathbb P^1,
           \qquad h=h_Y\circ f.
\]
For each ordinary value \(y\) of \(h\), the fibers of
\(f|_{h^{-1}(y)}\) are precisely the above classes. Moreover,
\(q_0=f^*q_{0,Y}\) for some meromorphic quadratic differential
\(q_{0,Y}\) on \(Y\).
\end{lemma}

\begin{proof}
Fix a disk of ordinary values common to all \(h\) in a small
neighborhood of a general point of \(N\). Note that
\([\ell_i]=[\ell_j]\) if and only if
\[
                    \frac{\partial}{\partial y}
                    \left(\frac{a_i^2}{a_j^2}\right)\equiv0
\]
on the disk. Expanding the left hand side at the center of the
disk, we see that the coefficients depend holomorphically on
\(X\). If one of them is not identically zero, it is nonzero
at a general \(X\). Since there are only finitely many pairs
\((i,j)\), we may assume that the classes do not vary with \(X\).

Let \(Z_0\) be the Galois closure of \(h\) and \(C\) the class
containing \(i\). Denote the stabilizers of \(i\) and \(C\) by
\(G_i\) and \(G_C\), respectively. By analytic continuation,
any element fixing \(i\) leaves \(C\) invariant. Thus
\(G_i\subseteq G_C\), which gives
\[
             f:X=Z_0/G_i\longrightarrow Y=Z_0/G_C.
\]
The fibers over an ordinary value are just the above classes.
By Section~\ref{sec:pencil}, the groups are locally constant
and the coverings are given by power maps near the ramification
points. Hence the factorization depends holomorphically on \(X\).

For \(i\in C\), the sum \(A_C=\sum_{j\in C}a_j^2\) is a constant
multiple of \(a_i^2\). If \(A_C\equiv0\) for some class, then by
transitivity the same holds for every class. This contradicts
Lemma~\ref{lem:trace}.

The stabilizer of \(C\) leaves \(A_C\) invariant and permutes
the elements of \(C\) transitively. Hence the constants \(a_i^2/A_C\),
\(i\in C\), are equal. Their sum is one. Thus \(a_i^2=A_C/|C|\)
and \(q_0=f^*q_{0,Y}\), where \(q_{0,Y}=(\deg f)^{-1}f_*q_0\).
\end{proof}

Since \(q_1=hq_0=f^*(h_Yq_{0,Y})\), Lemma~\ref{lem:factor-pencil}
gives
\[
 V=f^*V_Y,\qquad V_Y=\operatorname{span}\{q_{0,Y},h_Yq_{0,Y}\}.
\]
We call \(V_Y\) the \emph{reduced pencil}. Let \(D_Y\) be the
reduced divisor formed by the poles of the elements of \(V_Y\)
and put \(d=\deg f\).

\Needspace{5\baselineskip}
\begin{lemma}\label{lem:reduced-projection}
We have
\[
      V_Y\subseteq Q(Y,D_Y),\qquad f^*Q(Y,D_Y)\subseteq Q(X,D_X).
\]
The map \(P_Y=(f^*)^{-1}P_Xf^*\) is a contractive projection
of \(Q(Y,D_Y)\) onto \(V_Y\). Moreover, \((h_Y)_*q_{0,Y}\ne0\).
\end{lemma}

\begin{proof}
If some \(\eta\in V_Y\) has a pole of order at least two at
\(p\), then by \eqref{eq:pullback-order} so does \(f^*\eta\)
at each point of \(f^{-1}(p)\). This contradicts \(f^*\eta\in V\).
Thus \(V_Y\subseteq Q(Y,D_Y)\).

Note that every unramified preimage of a point of \(D_Y\) is a
pole of some element of \(V\) and hence is marked. Applying
\eqref{eq:pullback-order} again, we get the second inclusion.
Since \(P_X\) is the identity on \(f^*V_Y\), we have
\(P_Y|_{V_Y}=I\). For any \(\eta\in Q(Y,D_Y)\),
\[
      d\|P_Y\eta\|_1=\|P_Xf^*\eta\|_1
              \le\|f^*\eta\|_1=d\|\eta\|_1.
\]
Finally, \(d(h_Y)_*q_{0,Y}=(h_Y)_*f_*q_0=h_*q_0\ne0\)
by Lemma~\ref{lem:trace}.
\end{proof}

Denote by \(c\) the local map from \(N\) to \(\mathcal T(Y,D_Y)\)
given by \(X\mapsto(Y,D_Y)\).

\Needspace{6\baselineskip}
\begin{proposition}\label{prop:descent}
The projective rows of \(V_Y\) are distinct, and the square-root
representations of \(V_Y\) and \(V\) are unitarily equivalent.
Moreover, \(c\) is a holomorphic immersion. Modulo M\"obius transformations,
the finite signed branch values of \(V_Y\) define a map
of generic rank two.
\end{proposition}

\begin{proof}
By the construction of \(f\), distinct classes give distinct
projective rows of \(V_Y\). Write \(a_Y\) for the vector of
square-root coefficients of \(q_{0,Y}\). As \(q_0=f^*q_{0,Y}\),
after ordering the sheets and choosing the signs, we have
\[
              a(y)=(a_Y(y),\ldots,a_Y(y))\quad (d\text{ copies}).
\]
The correspondence \(a_Y(y)\mapsto a(y)/\sqrt d\) thus preserves
inner products. As the above formula holds after analytic continuation,
the resulting unitary map intertwines the two representations.

Let \(B_f\) denote the set of branch values of \(f\). Mark
\(D_Y\cup B_f\cup f(D_X)\) on \(Y\) and its inverse image on
\(X\). Now the family on \(X\) is the pullback of the one on
\(Y\). By forgetting the extra marked points on the latter,
we obtain the holomorphic map \(c\).

For any \(v\in T_XN\) and \(\eta\in V_Y\), as in the proof of
Lemma~\ref{lem:trace}, we have
\begin{equation}\label{eq:pairing}
 \langle v,f^*\eta\rangle
   =\langle dc(v),f_*f^*\eta\rangle=d\langle dc(v),\eta\rangle.
\end{equation}
Here \(\eta\) is holomorphic at the points we have forgotten.
Since \(f^*V_Y=Q_XN\simeq T_X^*N\), it follows that \(dc\)
is injective.

If the local monodromy acts trivially on the square-root space
of \(V_Y\), it fixes each projective row. The rows are distinct
and nonzero, so it fixes each sheet with positive sign. Thus
every branch value of \(h_Y\) is a signed branch value. The
same holds for every point of \(h_Y(D_Y)\), since a square
root changes sign around an unramified simple pole. All these
values are finite by the choice of \(q_0\).

Order the finite signed branch values locally and fix them
up to a M\"obius transformation. As the monodromy is locally constant, the
covering \(h_Y\) is then determined locally. The marked points
can be chosen in only finitely many ways in the prescribed
fibers. Hence \(c\) is locally constant on each fiber of the
map given by the branch values. The last assertion follows
from \(\rank dc=\dim N=2\).
\end{proof}

Note that in the above proof we only require that each unramified
preimage of \(D_Y\) be marked. We shall prove the compatibility of
the markings in Section~\ref{sec:global}.

\Needspace{6\baselineskip}
\subsection{Local monodromy}\label{subsec:rotations}

For the rest of this section let \(r\ge2\). To simplify notation,
we write \(X,h,q_0\) for \(Y,h_Y,q_{0,Y}\), respectively, and
mark only the poles of the reduced pencil.

By Lemma~\ref{lem:reduced-projection}, the proof of
Lemma~\ref{lem:budget} applies to \(V_Y\). Let \(y_1,\ldots,y_m\)
be the finite signed branch values. If \(s\) of the corresponding
monodromies are reflections and \(t\) are rotations, then by
\eqref{eq:budget} we have
\[
                   m=s+t=r+4-t.
\]

In order to vary \(y_1,\ldots,y_m\), we also allow a change of
basis of the pencil. For a M\"obius transformation sufficiently
close to the identity, let
\[
 \widetilde h=\frac{ah+b}{ch+d},\qquad
 \widetilde q_0=(ch+d)q_0,\qquad \delta=ad-bc.
\]
Since \(d\widetilde h=\delta(ch+d)^{-2}\,dh\), the square-root
coefficients are multiplied by \((ch+d)^{5/2}/\delta\).
Thus the finite signed branch values undergo the same M\"obius
transformation. The new fiber at infinity is unramified and
consists of simple zeros of
\(\widetilde q_0\).

Denote by \(\beta(v)=(u_1(v),\ldots,u_m(v))\) the ordered finite
signed branch values in this enlarged family, with
\(\beta(v_0)=(y_1,\ldots,y_m)\). By Proposition~\ref{prop:descent},
the configuration has generic rank at least two modulo M\"obius
transformations. Thus \(m\ge5\). Since the orbit of an ordered
configuration of at least three points has dimension three, we have
\begin{equation}\label{eq:rank-beta}
                    \rank d\beta_{v_0}\ge5
\end{equation}
at a general parameter \(v_0\).

Put
\[
 \iota_j\sigma=T_{j,\sigma}(0),\qquad B_{y_j}=\iota_j(B),\qquad
 L_j(\sigma)=X_j(0)^TA_j\iota_j\sigma.
\]
Substituting \eqref{eq:normalized-pair} in \(x^T\sigma=0\) and
putting \(z=0\), we get \(X_j(0)^T\iota_j\sigma=0\). Since
\(\iota_j\) is injective and \(X_j(0)\ne0\) by
Lemma~\ref{lem:normalized}, it follows that
\(B_{y_j}=\ker X_j(0)^T\).

\Needspace{4\baselineskip}
\begin{lemma}\label{lem:moving-branches}
Let \(\dot u=(\dot u_1,\ldots,\dot u_m)\in\im d\beta_{v_0}\).
Then
\[
                  \sum_{j=1}^m\dot u_j L_j=0.
\]
In particular, for \(K=\bigcap_{j=1}^m\ker L_j\), we have
\[
              \dim K\ge t,\qquad A_j\iota_j(K)\subseteq B_{y_j}.
\]
\end{lemma}

\begin{proof}
Choose a holomorphic curve \(v=v(\tau)\) such that \(v(0)=v_0\)
and \((\beta\circ v)'(0)=\dot u\). A dot denotes differentiation
at \(\tau=0\) with \(y\) fixed.

On a disk of ordinary values we choose \(a_v\) holomorphically
in \(v\). Keeping \(U\) fixed at \(v_0\), let \(x_v=U^Ta_v\).
Then \(x_{v_0}=x\). Note that as a loop varies continuously with
the branch values, the corresponding signed permutation \(P\)
is constant. Since \(P\) is orthogonal, \(PU=UM\) gives
\(U^TP=M^{-T}U^T\).

Hence \(x_v\) and \(x\) have the same monodromy.
Thus \(\sigma^T\dot x\,dy\) is single-valued for any \(\sigma\in B\).
In order to compute its residue at \(y_j\), put
\[
       x_v(y)=z^{-A_j^T}X_j(z,v),\qquad z=y-u_j(v).
\]
As in Lemma~\ref{lem:normalized}, \(X_j(z,v)\) is single-valued
and has order greater than \(-1\) by \eqref{eq:orders}.
Cauchy's formula on a fixed circle about \(0\) gives a
holomorphic extension in \((z,v)\) with \(X_j(z,v_0)=X_j(z)\).

Keeping \(y\) fixed, we have \(\dot z=-\dot u_j\). Differentiating
the above equality and using \eqref{eq:normalized-pair}, we get
\[
 \sigma^T\dot x
 =\frac{\dot u_j}{z}\,T_{j,\sigma}(z)^TA_j^TX_j(z)+O(1).
\]
It follows that
\[
 \Res_{y_j}(\sigma^T\dot x\,dy)
   =\dot u_j T_{j,\sigma}(0)^TA_j^TX_j(0)=\dot u_j L_j(\sigma).
\]
At infinity \(\sigma^T\dot x=O(y^{-2})\). Applying the residue
theorem on \(\mathbb P^1\), we obtain the first assertion.

By \eqref{eq:rank-beta}, the above relations imply that the
\(L_j\)'s span a space of dimension at most \(m-5\). Since
\(\dim B=r-1\), we get \(\dim K\ge r-1-(m-5)=t\).
Moreover, for any \(\sigma\in K\) we have
\(X_j(0)^TA_j\iota_j\sigma=L_j(\sigma)=0\), which gives
\(A_j\iota_j\sigma\in\ker X_j(0)^T=B_{y_j}\).
\end{proof}

\Needspace{4\baselineskip}
\begin{proposition}\label{prop:rotations}
Let \(r\ge2\). Then at a general point of \(N\), the local
monodromy of the reduced pencil is a reflection at every finite
signed branch value.
\end{proposition}

\begin{proof}
By Lemma~\ref{lem:moving-branches}, \(A_j\iota_j(K)\subseteq
\iota_j(B)\). Hence we can define
\[
                R_j=\iota_j^{-1}A_j\iota_j|_K:K\to B .
\]
If \(0\ne\iota_j\sigma\in B_{y_j}\) is an eigenvector of \(A_j\),
then by \eqref{eq:normalized-pair} its eigenvalue is the order of
\(\sigma\) at \(y_j\). By Lemma~\ref{lem:small-order}, this
eigenvalue is less than \(1/2\).

Note that \(\iota_j R_j(K)\subseteq B_{y_j}\cap\im A_j\).
For a reflection the only nonzero exponent is \(1/2\), so
\(R_j=0\). For a rotation the two nonzero exponents are
\(\alpha_j\) and \(1-\alpha_j\), where \(0<\alpha_j<1/2\).
Since \(B_{y_j}\) does not contain the eigenline corresponding
to \(1-\alpha_j\), we have \(\rank R_j\le1\).

For \(\sigma\in K\), put
\[
       F_\sigma(y)=\frac{d\sigma}{dy}
                 -\sum_{j=1}^m\frac{(R_j\sigma)(y)}{y-y_j}.
\]
Let \(z=y-y_j\). By \eqref{eq:normalized-pair}, we have
\[
 \frac{d\sigma}{dy}-\frac{(R_j\sigma)(y)}{z}
    =\frac{z^{A_j}}{z}
       \bigl(A_j\iota_j\sigma-\iota_j R_j\sigma+O(z)\bigr)
    =O(1).
\]
Here we used the definition of \(R_j\) and the fact that all
the exponents are nonnegative. Hence \(F_\sigma\) is holomorphic on
\(Z\) over the finite plane. Since \(F_\sigma(y)=O(y^{-1/2})\) at
infinity by Lemma~\ref{lem:normalized}, we get \(F_\sigma\equiv0\).

Comparing the coefficients of \(y^{-1/2}\), we have
\(\sum_jT_{\infty,R_j\sigma}=\tfrac12 T_{\infty,\sigma}\).
By Lemma~\ref{lem:normalized}, this gives
\[
                  \sum_{j=1}^m R_j\sigma=\tfrac12\sigma.
\]

Suppose that \(M_j\) is a rotation. Among the \(R_i\)'s with
\(i\ne j\), at most \(t-1\) are nonzero and each has rank at
most one. Since \(\dim K\ge t\), we can take
\(0\ne\sigma\in K\) such that \(R_i\sigma=0\) for all \(i\ne j\).
It follows that
\[
        A_j\iota_j\sigma=\iota_jR_j\sigma=\tfrac12\iota_j\sigma.
\]
This is impossible since \(\iota_j\sigma\ne0\) and neither
\(\alpha_j\) nor \(1-\alpha_j\) is equal to \(1/2\).
\end{proof}

\Needspace{8\baselineskip}
\subsection{The fixed divisor}\label{subsec:fixed-divisor}

We keep the notation \(W=H^0(X,K_X(-F))\). By
Proposition~\ref{prop:rotations}, at each finite signed branch
value \(y_j\) we can write, in the coordinates of
Lemma~\ref{lem:real},
\[
        \mathbb C^r=E_+\oplus E_-,\qquad
        E_\pm=\ker(M_j\mp I_r).
\]

\Needspace{5\baselineskip}
\begin{lemma}\label{lem:reflection-limit}
Put \(z=y-y_j\). In flat coordinates we have
\[
     \sigma(y)=\sigma_0+O(z^{1/2}),\qquad
     x(y)=z^{-1/2}v+O(1),
\]
where \(\sigma\mapsto\sigma_0\) is an isomorphism from \(B\)
onto \(E_+\) and \(0\ne v\in E_-\).
\end{lemma}

\begin{proof}
Denote by \(w_\pm\) the components of \(w\) in \(E_\pm\).
Since \(A_j\) acts on \(E_+\) and \(E_-\) by \(0\) and \(1/2\),
respectively, by \eqref{eq:normalized-pair} we have
\[
          \sigma_0=(\iota_j\sigma)_+,\qquad v=(X_j(0))_-.
\]
If \(\sigma_0=0\), then \(\sigma=O(z^{1/2})\), which implies
\(\sigma=0\) by Lemma~\ref{lem:small-order}. Hence the first
assertion follows from \(\dim B=\dim E_+=r-1\).

If \(v=0\), then \(X_j(0)\in E_+\). Consequently,
\[
       X_j(0)^T\sigma_0=X_j(0)^T\iota_j\sigma=0,\qquad \sigma\in B.
\]
Thus \(X_j(0)=0\), contrary to Lemma~\ref{lem:normalized}.
\end{proof}

\Needspace{4\baselineskip}
\begin{lemma}\label{lem:basefree}
The reduced pencil has no fixed divisor. Over a reflection value,
\(q_0\) has a simple pole on each sheet fixed with negative sign.
It is regular and nonzero at the points corresponding to the sheets
fixed with positive sign and to the pairs of interchanged sheets.
\end{lemma}

\begin{proof}
Since the projective rows are distinct and each row is nonzero,
only the identity signed permutation acts trivially on the
square-root space. It follows from Proposition~\ref{prop:rotations}
that the local degree of \(h\) over any finite value is at most two.

Let \(p\) be a point on the \(i\)-th sheet over a finite value
\(y_0\). Note that if \(F_p>0\), then \(p\) is unmarked, since
we have marked only the poles of the pencil. Thus
\(\ord_pq_0=F_p\), and by \eqref{eq:orders} we have
\(B_{\eta,i}(y)\to0\) as \(y\to y_0\) for any \(\eta\in W\).

We first consider the case where the monodromy at \(y_0\) is
trivial. If \(F_p>0\), then \(a_i(y_0)=0\) since \(h\) is
unramified at \(p\). On the other hand, by Lemma~\ref{lem:ann}
the above limit gives \(\ell_i\sigma(y_0)=0\) for any
\(\sigma\in B\). By Lemma~\ref{lem:normalized}, \(x(y_0)\ne0\)
and these \(\sigma(y_0)\) span \(\ker x(y_0)^T\).
Hence \(\ell_i=cx(y_0)^T\) for some \(c\ne0\), which implies
\[
           a_i(y_0)=\overline{\ell_i}x(y_0)
                    =\bar c\,\|x(y_0)\|^2\ne0.
\]
This is a contradiction.

Next suppose that \(y_0\) is a reflection value. If the
\(i\)-th sheet is interchanged with another one or is fixed
with negative sign, then \(\ell_i\) does not vanish on \(E_-\).
Since \(\dim E_-=1\), by Lemma~\ref{lem:reflection-limit}
we have \(\ord_{y-y_0}a_i=-1/2\). Hence by \eqref{eq:orders},
\[
        \ord_pq_0=e-2=
        \begin{cases}
        0,&\text{if the two sheets are interchanged},\\
        -1,&\text{if the sheet is fixed with negative sign}.
        \end{cases}
\]

It remains to consider a sheet fixed with positive sign.
Then \(\ell_i\) vanishes on \(E_-\), and \(a_i\) is bounded.
Choose \(w\in E_+\) with \(\ell_iw\ne0\). By
Lemmas~\ref{lem:reflection-limit} and~\ref{lem:ann}, there
exists \(\eta\in W\) such that
\[
               \lim_{y\to y_0}B_{\eta,i}(y)=\ell_iw\ne0.
\]
Thus \(F_p=0\). Since \(e=1\), \(q_0\) is regular and nonzero
at \(p\). By our choice of \(q_0\), \(F\) also misses the
fiber over infinity.
\end{proof}

\section{The dihedral surfaces}\label{sec:dihedral}

We first count the sheets fixed by each reflection for \(r\ge2\).
This will also be used in Section~\ref{sec:desboves}.

For a general member \((X,D)\) of the reduced family in
Proposition~\ref{prop:descent}, let
\[
 g=g(X),\qquad n=\deg D,\qquad h=q_1/q_0,\qquad b=\deg h.
\]
By Lemma~\ref{lem:basefree}, a general \(q_0\) has \(b\) simple
zeros and \(n\) simple poles, given by the points of
\(h^{-1}(\infty)\) and \(D\), respectively.

Denote by \(\widehat X\) the orientation double cover of \(q_0\),
and by \(Z\) and \(G\) the Galois closure and the monodromy group,
respectively, of the map
\[
            \widehat X\longrightarrow X\xrightarrow{h}\mathbb P^1.
\]
By Proposition~\ref{prop:rotations}, the monodromy around any
finite branch value acts on the square-root space as a reflection.

In the coordinates of Lemma~\ref{lem:real}, denote by
\(\mathcal L\) the set of lines spanned by the rows of \(U\).
We call them \emph{sheet lines}. Since the monodromy is transitive
on the sheets, \(\mathcal L\) is a single \(G\)-orbit.
Moreover, the lines are distinct. Hence each element in the
kernel fixes every sheet with positive sign. Thus we can identify
\(G\) with an irreducible subgroup of \(O(r,\mathbb R)\).

By Lemma~\ref{lem:budget}, the finite branch values of \(Z\)
give \(r+4\) reflections \(M_1,\ldots,M_{r+4}\). Their product is
\(-I_r\), the local monodromy at infinity. In particular, they
generate \(G\).

\Needspace{4\baselineskip}
\begin{lemma}\label{lem:fixed-sheets}
Let \(f_j^+\) and \(f_j^-\) denote the numbers of sheet lines on
which \(M_j\) acts by \(1\) and \(-1\), respectively. Then
\begin{equation}\label{eq:coxeter-positive}
       \sum_{j=1}^{r+4} f_j^-=n,\qquad
       \sum_{j=1}^{r+4} f_j^+=(r-1)b.
\end{equation}
\end{lemma}

\begin{proof}
By Lemma~\ref{lem:basefree}, the negative fixed sheets correspond
precisely to the poles of \(q_0\). This gives the first equality.

Over the \(j\)-th value there are
\((b-f_j^+-f_j^-)/2\) ramification points, each of local degree
two. Since \(h\) is unramified over \(\infty\), by the
Riemann--Hurwitz formula we have
\[
 2g-2=-2b+\frac12\sum_{j=1}^{r+4}(b-f_j^+-f_j^-).
\]
It follows that \(\sum_j f_j^+=rb-(4g-4+n)=(r-1)b\).
\end{proof}

In the following we consider the case \(r=2\). Then \(b\ge3\)
by Lemma~\ref{lem:cubic}, and by \eqref{eq:coxeter-positive},
\begin{equation}\label{eq:dihedral-positive}
                     \sum_{j=1}^6 f_j^+=b.
\end{equation}

\Needspace{4\baselineskip}
\begin{lemma}\label{lem:dihedral-order}
Suppose that \(r=2\). There exist a reflection \(s\) fixing a row
of \(U\) and a rotation \(R\) through \(\pi/m\) such that
\[
        G=\langle R,s\rangle,\qquad R^m=-I,\qquad b=m.
\]
Write \(M_j=R^{k_j}s\), \(1\le j\le6\). Then exactly \(m\)
of the integers \(k_j\) are even. Moreover,
\[
               (m,g,n)\in\{(3,1,3),(4,1,4),(5,2,1)\}.
\]
\end{lemma}

\begin{proof}
As \(-I\in G\), the rotations form a cyclic group of even order,
say \(2m\), generated by the rotation \(R\) through \(\pi/m\).
By \eqref{eq:dihedral-positive}, we can take a reflection \(s\)
fixing a row of \(U\). Let \(v\) be a real unit vector along its axis.
The fixed row is a multiple of \(v^T\). Thus \([v]\) is a
sheet line. Since \(G=\langle R,s\rangle\) and \(R^m=-I\),
by transitivity the sheet lines are precisely
\[
                       [R^iv],\qquad 0\le i<m.
\]
In particular, \(b=m\).

Note that \(M_jR^iv=R^{k_j-i}v\). Thus \(M_j\) fixes \(R^iv\)
if and only if \(2i\equiv k_j\pmod{2m}\), and sends it to
\(-R^iv\) if and only if \(2i\equiv k_j+m\pmod{2m}\). Hence
\[
     f_j^+=\mathbf 1_{\{k_j\text{ even}\}},\qquad
     f_j^-=\mathbf 1_{\{k_j+m\text{ even}\}}.
\]
By \eqref{eq:dihedral-positive}, exactly \(m\) of the \(k_j\)'s
are even. If \(m=6\), then \(M_1,\ldots,M_6\) generate a
subgroup of \(\langle R^2,s\rangle\), which is a proper subgroup
of \(G\). Thus \(3\le m\le5\).

By Lemma~\ref{lem:fixed-sheets}, \(n=\sum_j f_j^-\) is \(6-m\)
for odd \(m\) and \(m\) for even \(m\). Substituting in
\(4g-4=m-n\), we get the desired triples.
\end{proof}

We now identify these three cases with the surfaces of Eskin,
McMullen, Mukamel and Wright.

\Needspace{4\baselineskip}
\begin{proposition}\label{prop:dihedral}
If \(r=2\), the reduced family and its pencil are locally those
of one of the following three surfaces at a general point.
\[
\begin{array}{c|c|c|c}
 \deg h & g(X)&\deg D&\text{Teichm\"uller lift}\\ \hline
 3&1&3&N_{6,3}\\
 4&1&4&N_{8,4}\\
 5&2&1&N_{10,5}
\end{array}
\]
\end{proposition}

\begin{proof}
By Lemma~\ref{lem:dihedral-order}, the stabilizers of the initial
line and its signed row are \(\langle s,R^m\rangle\) and
\(\langle s\rangle\), respectively. Thus
\[
        X=Z/\langle s,R^m\rangle,\qquad \widehat X=Z/\langle s\rangle.
\]
Among the six reflections, \(m\) are conjugate to \(s\) and \(6-m\)
to \(Rs\). Since the monodromy at infinity is \(R^m\), by
\cite[(3.7)]{EMMW} the map \(\widehat X\to\mathbb P^1\) is a
dihedral covering of type \((2m,m,6)\).

Let \(\omega\) be a square root of the pullback of \(q_0\) to
\(\widehat X\) and \(p:Z\to\widehat X\) the quotient map. Over a
simple zero and a simple pole of \(q_0\), the orders of \(\omega\)
are \(2\) and \(0\), respectively. Hence the zero divisor of
\(\omega\) is twice the reduced fiber over \(\infty\).

In order to apply the criterion following \cite[(3.8)]{EMMW},
consider the translates of \(p^*\omega\). Locally these are
\(\pm a_i(y)\,dy\) and their span is dual to the square-root
representation. On this space \(R^*\) has eigenvalues
\(e^{\pi i/m}\) and \(e^{-\pi i/m}\). Consequently,
\[
      \bigl(R^*+(R^{-1})^*\bigr)p^*\omega
                      =2\cos(\pi/m)\,p^*\omega.
\]
This gives \((\widehat X,\omega)\in\Omega D_{2m,m,6}\) and,
by taking the quotient by \(R^m\), \((X,q_0)\in QF_{2m,m}\).

By \cite[Theorems~1.3 and~6.1]{EMMW}, \(F_{2m,m}\) is an
irreducible totally geodesic surface. As the reduced family has
dimension two by Proposition~\ref{prop:descent}, its image contains
an open subset of the smooth locus of \(F_{2m,m}\).

Now let \(q_0\) vary in the reduced pencil. By the invariance of
the closure of \(QF_{2m,m}\) \cite[proof of Theorem~6.1]{EMMW},
the disk determined by each general \(q_0\) projects into
\(F_{2m,m}\). At a general point all these disks lift to the
same local branch. Choosing two independent differentials in the reduced
pencil, we see that the two pencils coincide.
\end{proof}

We shall also need to know the pencil on each of the three
surfaces constructed in \cite{EMMW}.

\Needspace{4\baselineskip}
\begin{lemma}\label{lem:dihedral-pencil}
For \(m=3,4,5\), let \(X\) be a general point of \(N_{2m,m}\)
and \(h:X\to\mathbb P^1\) the degree \(m\) map in the dihedral
construction. Choose the coordinate on \(\mathbb P^1\) so that
the special value is \(\infty\). Then, for some \(q_0\),
\[
 Q_XN_{2m,m}=\operatorname{span}\{q_0,hq_0\},\qquad
 \operatorname{div}(q_0)=h^*(\infty)-D_X.
\]
Moreover, the square-root representation has rank two and its
projective monodromy group is a dihedral group of order \(2m\).
\end{lemma}

\begin{proof}
Let \(q_0\) correspond to the special value \(\infty\). By the
proof of \cite[Theorem~6.1]{EMMW}, we can vary this value while
keeping \(X,D_X\) and \(h\) fixed. For a general finite value
\(a\), denote the corresponding differential by \(q_a\).
Since the poles of \(q_a\) and \(q_0\) are the same, we have
\[
 \operatorname{div}(q_a/q_0)=h^*(a)-h^*(\infty)
                            =\operatorname{div}(h-a).
\]
Thus \(q_a=c(h-a)q_0\) for some \(c\ne0\). As \(h\) is
nonconstant and \(\dim Q_XN_{2m,m}=2\), the first assertion follows.

Let \(\alpha=p^*\omega\) as in the preceding proof. Applying
the criterion following \cite[(3.8)]{EMMW}, we can write
\[
       \alpha=\alpha_++\alpha_-,\qquad
       R^*\alpha_\pm=e^{\pm\pi i/m}\alpha_\pm.
\]
Note that \(s^*\alpha=\alpha\) and \(sRs=R^{-1}\). Comparing
the two components of \(s^*\alpha\) and \(\alpha\), we have
\(s^*\alpha_+=\alpha_-\). In particular, neither component
vanishes. Since the two eigenvalues are distinct, \(\alpha\)
and \(R^*\alpha\) span \(\mathbb C\alpha_++\mathbb C\alpha_-\).
This space contains all the translates of \(\alpha\), so the
dual square-root representation has dimension two.

Taking \(z=u/v\) for the line spanned by \(u\alpha_++v\alpha_-\),
we see that \(R^*\) and \(s^*\) act by \(z\mapsto e^{2\pi i/m}z\)
and \(z\mapsto1/z\), respectively.
They generate the dihedral group of order \(2m\).
\end{proof}

\Needspace{10\baselineskip}

\section{The Desboves surface}\label{sec:desboves}

Now we consider the case \(r\ge3\). We first show that
\(G=W(F_4)\). Then, by considering four special fibers of \(h\),
we determine the equation of \(X\) and its four marked points.

\subsection{Reflection groups of higher rank}\label{subsec:coxeter}

We use the notation of Section~\ref{sec:dihedral} and put \(W=G\).
For the degree \(b\) of \(h\) we have
\[
           b=4g-4+n,\qquad b\ge\binom{r+1}{2}
\]
by Lemmas~\ref{lem:basefree} and~\ref{lem:cubic}.

Let \(v\) be a row of \(U\). For each conjugacy class \(\alpha\)
of reflections in \(W\), denote by \(c_\alpha(v)\) the number
of reflections in \(\alpha\) fixing \(v\), and put
\(s_\alpha=\#\{j:M_j\in\alpha\}\).

Fix \(M_j\in\alpha\). Each reflection in \(\alpha\) fixes
\(f_j^+\) sheet lines pointwise. On the other hand, by transitivity,
each sheet line is fixed pointwise by \(c_\alpha(v)\) reflections in
\(\alpha\). Hence \(|\alpha|f_j^+=b\,c_\alpha(v)\). It follows
from Lemma~\ref{lem:fixed-sheets} that
\begin{equation}\label{eq:coxeter-count}
       \sum_\alpha s_\alpha\frac{c_\alpha(v)}{|\alpha|}=r-1,
       \qquad\sum_\alpha s_\alpha=r+4.
\end{equation}

By the classification of irreducible finite real reflection groups
\cite[Chapter~2]{Humphreys}, the possible types of rank \(r\ge3\)
containing \(-I_r\) are
\[
 B_r,\quad D_r\ (r\text{ even}),\quad F_4,\quad
 H_3,\quad H_4,\quad E_7,\quad E_8.
\]
For the last four types there is one class of reflections, of size
\(15,60,63,120\), respectively \cite[Remark~2.48]{Heckman}.
By \eqref{eq:coxeter-count}, \(c_\alpha(v)\) would be
\(30/7,45/2,378/11,70\), respectively. The first three are not
integers. In \(E_8\), the roots perpendicular to \(v\) form a simply
laced root subsystem of rank at most seven. It has at most \(126\)
roots, hence at most \(63\) reflections.

We shall use the following count for the remaining three types.
Let \(k\) be the number of zero coordinates of \(v\), and let the
distinct nonzero squares of its coordinates have multiplicities
\(m_1,\ldots,m_u\). The number \(c\) of reflections in the roots
\(e_i\pm e_j\) fixing \(v\) satisfies
\begin{equation}\label{eq:root-count}
        c=k(k-1)+\sum_{\nu=1}^u\binom{m_\nu}{2}
          \le k(k-1)+\binom{r-k}{2}.
\end{equation}
In fact, both \(e_i+e_j\) and \(e_i-e_j\) are perpendicular to
\(v\) if \(v_i=v_j=0\). Otherwise exactly one is perpendicular
to \(v\) when \(v_i^2=v_j^2\), and neither is when the squares differ.

\Needspace{5\baselineskip}
\begin{lemma}\label{lem:exclude-bd}
The group \(W\) is of neither type \(B_r\) nor type \(D_r\).
\end{lemma}

\begin{proof}
Suppose that \(W\) is of type \(B_r\) or \(D_r\). We may assume
that at least two coordinates of \(v\) are nonzero. Otherwise
the orbit of \([v]\) consists of the coordinate lines, which gives
\(b=r<\binom{r+1}{2}\). Thus \(k\le r-2\).

Denote by \(s_L\) the number of the \(M_j\)'s corresponding to
\(e_i\pm e_j\) and by \(s_S\) the number of coordinate reflections.
For \(D_r\) we have \(s_S=0\).

Consider the covering of \(\mathbb P^1\) corresponding to the
action of \(W\) on the \(r\) coordinate lines. It is connected
since the action is transitive. A reflection in \(e_i\pm e_j\)
interchanges the \(i\)-th and \(j\)-th lines, while a coordinate
reflection fixes all the lines. Note that \(-I_r\) also fixes
all the lines. Hence the total ramification is \(s_L\). Let \(g_0\)
denote the genus of the covering surface. By Riemann--Hurwitz,
\(s_L=2r-2+2g_0\). On the other hand, by \eqref{eq:coxeter-count},
\[
        s_L+s_S=r+4,\qquad
        \frac{s_S k}{r}+\frac{s_L c}{r(r-1)}=r-1.
\]

If \(g_0\ge1\), then \(2r\le s_L\le r+4\). Since \(r\ge3\)
and \(s_L\) is even, we only need to consider two cases.

For \((r,s_L)=(4,8)\), we get \(c=9/2\), a contradiction.
For \((r,s_L)=(3,6)\), we have \(c=2-k/3\). Since \(k\le1\)
and \(c\) is an integer, \(k=0\) and \(c=2\). However, when
\(k=0\), the number of equal pairs among \(v_1^2,v_2^2,v_3^2\)
can only be \(0,1\) or \(3\).

Now \(s_L=2r-2\) and \(s_S=6-r\). Applying \eqref{eq:root-count},
we obtain
\[
       r(r-1)=(6-r)k+2c\le r(r-1)+k(3k+5-3r).
\]
As \(k\le r-2\), we have \(3k+5-3r\le-1\). Hence \(k=0\) and
equality holds in \eqref{eq:root-count}. It follows that all the
coordinates of \(v\) have the same square. Since \(W\) acts by
signed permutations, \(t_1^2-t_2^2\) vanishes on every row of
\(U\), which contradicts Lemma~\ref{lem:cubic}.
\end{proof}

It remains to consider \(W(F_4)\). The long root lines are
\([e_i\pm e_j]\), \(i<j\). The short root lines are the four
coordinate axes and the eight lines \([1:\pm1:\pm1:\pm1]\).
The orthogonal transformation given on each of the coordinate
planes \((1,2)\) and \((3,4)\) by
\[
             \frac1{\sqrt2}\begin{pmatrix}1&1\\1&-1\end{pmatrix}
\]
interchanges these two orbits.

\Needspace{6\baselineskip}
\begin{proposition}\label{prop:coxeter}
If \(r\ge3\), the signed monodromy representation is the reflection
representation of \(W(F_4)\). The sheet lines form one of its two
orbits of twelve root lines. Four of the \(M_j\) are long root
reflections and four are short root reflections. Moreover,
\(g(X)=3\) and \(\deg D=4\).
\end{proposition}

\begin{proof}
By Lemma~\ref{lem:exclude-bd} and the preceding discussion,
\(W=W(F_4)\). Both reflection classes have size twelve. Thus
\eqref{eq:coxeter-count} gives
\[
       s_L c_L(v)+s_S c_S(v)=36,\qquad s_L+s_S=8.
\]
At least five reflections in one class fix \(v\). Interchanging
the two orbits if necessary, assume that \(c_L(v)\ge5\).
By \eqref{eq:root-count} with \(r=4\), either \(k=3\), or \(k=0\)
and all four coordinates have the same square. In both cases
\([v]\) is a short root line. By transitivity we may take
\([v]=[e_1]\). Then \(c_L(v)=6\) and \(c_S(v)=3\), so
\(s_L=s_S=4\).

Hence \(b=12\). A reflection fixes a sheet with negative sign
precisely when its normal line belongs to the sheet orbit.
By Lemma~\ref{lem:fixed-sheets}, \(n=4\). The equality
\(b=4g-4+n\) gives \(g=3\).
\end{proof}

\Needspace{7\baselineskip}
\subsection{Lam's construction}\label{subsec:desboves}

As in \cite[\S\S2.3--2.4]{Lam}, put
\(H=x^3+y^3+z^3\), \(P=xyz\) and
\[
 F_1=x(y^3-z^3),\qquad F_2=y(z^3-x^3),\qquad F_3=z(x^3-y^3).
\]
For a line \(L=\{\ell=Ax+By+Cz=0\}\), put
\begin{equation}\label{eq:quartic}
 F_L=AF_1+BF_2+CF_3,\qquad X_L=\{F_L=0\},\qquad D_L=X_L\cap L.
\end{equation}
The Desboves locus is the Zariski closure in \(\mathcal M_{3,4}\)
of the pairs \((X_L,D_L)\) for general \(L\).
We order the four points and take one irreducible component.
By Lam \cite[Corollary~2.9.4]{Lam}, this locus is a totally
geodesic surface. Its lift \(N_{F_4}\) to \(\mathcal T_{3,4}\)
is a closed totally geodesic complex submanifold
\cite[Remark~3.6 and Lemma~5.1]{AHW}. In Lam's notation,
\(\mathcal N_{F_4}\) denotes the four-dimensional locus of
quadratic differentials over this surface.

For general \(L\), adjunction gives
\(K_{X_L}\simeq\mathcal O_{X_L}(1)\). Put
\begin{equation}\label{eq:desboves-pencil}
      V_L=\operatorname{span}\left\{
           \left.\frac H\ell\right|_{X_L},
           \left.\frac P\ell\right|_{X_L}\right\}
           \subset Q(X_L,D_L).
\end{equation}

\Needspace{4\baselineskip}
\begin{proposition}\label{prop:desboves}
Let \(X_L\) be a general point of \(N_{F_4}\). Then
\(Q_{X_L}N_{F_4}=V_L\). Moreover, \(V_L\) is reduced and its
square-root representation is the reflection representation of
\(W(F_4)\).
\end{proposition}

\begin{proof}
Choose two linearly independent general elements of \(V_L\).
The corresponding Teichm\"uller disks project into the Desboves
locus by \cite[Definition~2.4.1 and
Proposition~2.9.2]{Lam}. At a general point \(X_L\), the inverse
image of this locus has only one branch. Thus both disks lie in
\(N_{F_4}\) near their center. By the identity theorem they lie
entirely in the closed submanifold \(N_{F_4}\). It follows that
\(Q_{X_L}N_{F_4}=V_L\), since \(\dim Q_{X_L}N_{F_4}=2\).

Take a general basis \(q_0,q_1\) of \(V_L\). Note that the
denominator \(\ell\) in \eqref{eq:desboves-pencil} cancels in
the quotient. Hence \(y=q_1/q_0\) is obtained from \([H:P]|_{X_L}\)
by a M\"obius transformation. On the orientation cover of \(q_0\),
let \(\omega\) be a square root of the pullback. We consider
the conjugates of \(\omega\) on the Galois closure of the
composite map to \(\mathbb P^1\). By \cite[Proposition~2.6.4 and
Corollary~2.8.2]{Lam}, they correspond to the twenty-four short
roots of \(W(F_4)\).

On the other hand, these conjugates are locally
\(\pm a_i(y)\,dy\). Since no two short roots are proportional
unless they differ by a sign, the twelve sheet lines are distinct.
Thus \(V_L\) is reduced. The span of the conjugates is dual to
the square-root representation, which proves the last assertion
by the self-duality of the reflection representation.
\end{proof}

In order to prove Theorem~\ref{thm:bounded}, we need to know
for which lines \(L\) the curve \(X_L\) is smooth. Denote by
\(E_t\) the cubic \(H-tP=0\), put \(E_\infty=\{P=0\}\) and let
\[
 \mathcal U=\{[A:B:C]\in\mathbb P^2:
       (A^3-B^3)(B^3-C^3)(C^3-A^3)\ne0\}.
\]

\Needspace{4\baselineskip}
\begin{lemma}\label{lem:hesse-parameter}
The quartic \(X_L\) is smooth if and only if \(L\in\mathcal U\).
In this case \([H:P]|_L:L\to\mathbb P^1\) is of degree three
with four distinct ramification points given by \(D_L\).
\end{lemma}

\begin{proof}
For any \(\epsilon\) with \(\epsilon^3=1\), by \eqref{eq:quartic}
we have
\[
            F_L(\epsilon y,y,z)=(A\epsilon-B)y(y^3-z^3).
\]
If \(A^3=B^3\), we can choose \(\epsilon\) such that
\(A\epsilon=B\). Then \(X_L\) contains the line \(x=\epsilon y\)
and is singular. By symmetry the same holds if \(B^3=C^3\)
or \(C^3=A^3\).

Conversely, let \(L\in\mathcal U\). If \(X_L\) has a singular
point, then \(A\nabla F_1+B\nabla F_2+C\nabla F_3=0\) at this
point. It follows that
\[
 0=\det\frac{\partial(F_1,F_2,F_3)}{\partial(x,y,z)}
     =8(x^3-y^3)(x^3-z^3)(y^3-z^3).
\]
We may assume that the point lies on \(x=\epsilon y\) for
some \(\epsilon^3=1\). As \(A^3\ne B^3\), the above restriction
of \(F_L\) has four simple zeros, a contradiction.

For \(L\in\mathcal U\), none of the nine points of \(H=P=0\)
lies on \(L\). Thus the two cubics \(H|_L,P|_L\) define a map
of degree three.
Since
\[
       (F_1,F_2,F_3)=\tfrac13\nabla H\times\nabla P,
\]
the Jacobian determinant of the two binary cubics \(H|_L,P|_L\)
is a nonzero constant times \(F_L|_L\).

Each singular member of the Hesse pencil is a triangle, and
the flexes of each smooth member are precisely the nine base
points \cite[\S2.2]{Lam}. Since \(L\) avoids the base points,
no fiber on \(L\) has a point of multiplicity three. Thus all
ramification points are simple, and there are four of them by
Riemann--Hurwitz.
\end{proof}

\Needspace{6\baselineskip}
\begin{lemma}\label{lem:hesse-smooth}
For every \(L\in \mathcal U\), the map \(L\mapsto X_L\) has rank two in
local Teichm\"uller coordinates.
\end{lemma}

\begin{proof}
Since \(X_L\) is canonically embedded, an infinitesimally trivial
variation satisfies
\[
       \dot F_L=(M(x,y,z)^T)\cdot\nabla F_L+cF_L
\]
for some \(M=(m_{ij})\in\mathfrak{gl}_3(\mathbb C)\) and
\(c\in\mathbb C\). We may assume that \(C\ne0\).

Comparing the coefficients of \(x^4,y^4,z^4,x^2y^2,x^2yz,xy^2z\),
we obtain
\[
 \begin{aligned}
 C m_{31}&=B m_{21},& C m_{32}&=A m_{12},& A m_{13}&=B m_{23},\\
 B m_{12}&=A m_{21},& C m_{12}&=B m_{13},& C m_{21}&=A m_{23}.
 \end{aligned}
\]
It follows that \(B^2m_{13}=A^2m_{23}\). Since \(A^3\ne B^3\),
we get \(m_{13}=m_{23}=0\). Thus \(M\) is diagonal.

If \(A\ne0\), comparing the coefficients of \(xy^3\) and \(xz^3\)
gives \(m_{22}=m_{33}\). Similarly, \(B\ne0\) gives
\(m_{11}=m_{33}\), and \(C\ne0\) gives \(m_{11}=m_{22}\).
At least two of these equalities hold. Thus \(M\) is scalar and
\(\dot F_L\) is proportional to \(F_L\), as desired.
\end{proof}

\Needspace{4\baselineskip}
\begin{lemma}\label{lem:proper-des}
The map \(L\mapsto(X_L,D_L)\) from \(\mathcal U\) to the moduli
space of genus three curves with four unordered marked points
is proper.
\end{lemma}

\begin{proof}
Let \(L_j\in\mathcal U\) and \(L_j\to L\notin\mathcal U\). By
compactness of the parameter plane, it suffices to show that
\(X_{L_j}\) leaves every compact subset of \(\mathcal M_3\).

Since two coordinates of \(L\) have the same cube, by permuting
the coordinates and multiplying one of them by a cube root of
unity, we may assume that \(L=[a:a:c]\). Then
\[
    F_L=(x-y)\bigl(cz(x^2+xy+y^2)-a(xy(x+y)+z^3)\bigr).
\]
In the chart \(x=1\), write
\[
 f_j(y,z)=F_{L_j}(1,y,z),\qquad F_L(1,y,z)=(1-y)g(y,z).
\]
We choose the coefficients of \(L_j\) so that
\(f_j\to(1-y)g\). Note that \(g(1,z)=3cz-a(2+z^3)\) has a
simple zero \(z_0\). For \(a=0\) this is clear. If
\(a\ne0\), a triple zero would be at the origin since the coefficient
of \(z^2\) vanishes. But the constant term is nonzero.

Take \(\epsilon>0\) sufficiently small so that \(g(1,z)\ne0\)
for \(0<|z-z_0|\le\epsilon\). For fixed \(R>2\pi\), we consider
the annulus
\[
       A_R=\{z:\epsilon e^{-2R}<|z-z_0|<\epsilon\}.
\]
Note that \(\partial_y F_L(1,1,z)=-g(1,z)\ne0\) on \(\overline A_R\).
By the implicit function theorem, for large \(j\) we can solve
\(f_j(y,z)=0\) for \(y=y_j(z)\) holomorphically near
\(\overline A_R\), with \(y_j\to1\) uniformly there.

Let \(\gamma_j\) be the curve on the graph projecting onto
\(|z-z_0|=\epsilon e^{-R}\) with positive orientation. By adjunction,
\(\omega_j=dz/(\partial_y f_j)\) on the graph extends to a
holomorphic one-form on \(X_{L_j}\), corresponding to the
linear form \(x\) up to sign. Thus
\[
 \int_{\gamma_j}\omega_j
    \longrightarrow -\int_{|z-z_0|=\epsilon e^{-R}}
                            \frac{dz}{g(1,z)}
    =-\frac{2\pi i}{\partial_z g(1,z_0)}\ne0.
\]
In particular, \(\gamma_j\) is not contractible in \(X_{L_j}\)
for large \(j\).

Let \(\Delta_R=\{w:|w|<R\}\) and \(z(w)=z_0+\epsilon e^{w-R}\).
The holomorphic map
\[
          \Delta_R\longrightarrow X_{L_j},\qquad
          w\longmapsto [1:y_j(z(w)):z(w)]
\]
takes the segment \([0,2\pi i]\) onto \(\gamma_j\). By the
Schwarz--Pick lemma, the length of \(\gamma_j\) in \(X_{L_j}\)
is bounded above by the hyperbolic length of this segment in
\(\Delta_R\). Letting first \(j\to\infty\) and then \(R\to\infty\),
we see that the systole of \(X_{L_j}\) tends to zero.
\end{proof}

\Needspace{8\baselineskip}
\subsection{Recovery of the marked quartic}\label{subsec:recognition}

Let \((X,D)\) be as in Proposition~\ref{prop:coxeter}. We first
determine the canonical image of \(X\) by considering a fiber
of \(h\) whose local monodromy is a short root reflection.
Interchanging the two
root orbits if necessary, we may take the twelve sheet lines
to be \([e_i\pm e_j]\), \(1\le i<j\le4\).

\Needspace{7\baselineskip}
\begin{lemma}\label{lem:recognition-triangles}
The canonical map embeds \(X\) as a smooth plane quartic and
\(D\sim K_X\). The fibers of \(h\) are cut out by a pencil of
plane cubics without a common component. The four fibers
corresponding to short root reflections are cut out by
triangles whose vertices lie on \(X\).
\end{lemma}

\begin{proof}
Let \(a\) be a branch value corresponding to a short root
reflection. We may assume that the reflection changes the sign
of the first coordinate. It interchanges \([e_1+e_i]\) and
\([e_1-e_i]\), \(2\le i\le4\), and fixes the other six sheets
with positive sign. In particular, none of the nine points
over \(a\) is a pole or a zero of \(q_0\) by
Lemma~\ref{lem:basefree}.

By Lemma~\ref{lem:reflection-limit}, we can choose a basis
\(\sigma_2,\sigma_3,\sigma_4\) of \(B\) such that
\(\sigma_i(y)\to e_i\) as \(y\to a\). Let \(\eta_i\) be the
holomorphic one-form given by \(B_{\eta_i}=U\sigma_i\) in
Lemma~\ref{lem:ann}. Since \(U\) is injective, the \(\eta_i\)'s
are linearly independent. As \(g(X)=3\), they give a basis of
\(H^0(X,K_X)\).

Let \(p\in h^{-1}(a)\) and let \(\ell=(w_1,w_2,w_3,w_4)\)
be a row of \(U\) corresponding to a sheet over \(p\). For a
suitable choice of \(\sqrt{q_0}\) near \(p\), we have
\[
       \frac{\eta_i}{\sqrt{q_0}}(p)
            =\lim_{y\to a}\ell\sigma_i(y)=w_i,\qquad 2\le i\le4.
\]
Thus the canonical image of \(p\) is \([w_2:w_3:w_4]\).
The three ramification points give \(P_i=[e_i]\), \(2\le i\le4\),
and the other six points give \(P_{ij}^{\pm}=[e_i\pm e_j]\),
\(2\le i<j\le4\).

Note that \(P_i,P_j,P_{ij}^+,P_{ij}^-\) are four distinct
points on the same line. Thus the canonical image cannot be a
conic. Since \(g(X)=3\), the canonical map embeds \(X\) as a
smooth plane quartic.

Let \(T_a\) be the triangle with vertices \(P_2,P_3,P_4\).
By B\'ezout's theorem, the above four points give all the
intersections of \(P_iP_j\) with \(X\), each with multiplicity
one. Counting each vertex twice, we have
\[
      T_a|_X=2\sum_{i=2}^4P_i+
        \sum_{2\le i<j\le4}(P_{ij}^++P_{ij}^-)=h^*(a).
\]
By \eqref{eq:degree} and Lemma~\ref{lem:basefree}, we have
\(h^*(a)\sim2K_X+D\). On the other hand, \(T_a|_X\sim3K_X\).
Hence \(D\sim K_X\).

Consider the restriction map
\[
        H^0(\mathbb P^2,\mathcal O(3))\longrightarrow H^0(X,3K_X).
\]
Since the restriction is injective and both spaces have dimension
ten, it is an isomorphism. Thus the fibers of \(h\) determine a
unique pencil of cubics. Its base locus misses \(X\), so the
cubics have no common component. The above argument applies to each of the four
values of \(a\) corresponding to short root reflections.
\end{proof}

\Needspace{6\baselineskip}
\begin{lemma}\label{lem:recognition-hesse}
In suitable homogeneous coordinates the pencil of cubics in
Lemma~\ref{lem:recognition-triangles} is the Hesse pencil generated
by \(H=x^3+y^3+z^3\) and \(P=xyz\), and \(X=X_L\) for some
\(L\in\mathcal U\).
\end{lemma}

\begin{proof}
Take one of the triangles to be \(xyz=0\). No vertex of this
triangle is a base point, since it lies on \(X\). Hence all
three coefficients in the equation of any side of a second
triangle are nonzero. After multiplying \(x,y,z\) by suitable
constants, we may take \(x+y+z=0\) as one of its sides.

Denote the intersections of the two triangles by
\[
        [0:1:-a],\qquad [-b:0:1],\qquad [1:-c:0],
        \qquad a\in A_1,\ b\in A_2,\ c\in A_3.
\]
Since no vertex of either triangle is a base point, each
\(A_i\) consists of three distinct nonzero numbers. To see that
\(1\in A_i\), it suffices to intersect the side chosen above
with \(xyz=0\).

Fix \(a\in A_1\). Each of the other three triangles has a side
through \([0:1:-a]\). These three sides are distinct. Otherwise
all the cubics in the pencil would have a common component.
These lines pair the three points on \(y=0\) given by \(A_2\)
with those given by \(A_3\) on \(z=0\). For each pair, expanding
the determinant of the three homogeneous coordinate vectors
gives \(abc=1\). Thus
\[
                  aA_2=A_3^{-1},\qquad a\in A_1.
\]
Note that \(1\in A_1\). Thus \(A_3^{-1}=A_2\) and \(aA_2=A_2\)
for every \(a\in A_1\). Since \(1\in A_2\), the last equality gives
\(A_1\subseteq A_2\). Both sets consist of three elements. Hence
\(A_1=A_2\) is a group of order three under multiplication and we get
\[
              A_1=A_2=A_3=\{z\in\mathbb C:z^3=1\}.
\]
In particular, \(H\) vanishes at the nine base points. These
points form the complete intersection of two cubics generating
the pencil. Hence \(H\) belongs to the pencil, which proves
the first assertion.

By Lemma~\ref{lem:recognition-triangles}, the quartic \(X\) passes
through the three coordinate points and the nine vertices of the
other three triangles. At each of these nine points we have
\(\nabla(H-tP)=0\) for some \(t\). Multiplying the three
equations by \(x,y,z\), respectively, we obtain
\[
                      3x^3=3y^3=3z^3=txyz.
\]
Since the vertices are distinct, they give all the common
zeros of \(x^3-z^3\) and \(y^3-z^3\). The equation of \(X\) is therefore
\[
                 l_1(x^3-z^3)+l_2(y^3-z^3)=0
\]
for some linear forms \(l_1,l_2\). Substituting the coordinate
points gives \(l_1=Cz-By\) and \(l_2=Ax-Cz\). By
\eqref{eq:quartic}, \(X=X_L\) for \(L=\{Ax+By+Cz=0\}\).
Since \(X\) is smooth, \(L\in\mathcal U\) by
Lemma~\ref{lem:hesse-parameter}.
\end{proof}

It remains to determine which points of \(X_L\) are marked.
Denote by \(\Gamma\) the permutation group on the twelve sheets
given by the monodromy of \(h\).

\Needspace{4\baselineskip}
\begin{lemma}\label{lem:intrinsic-marking}
Suppose that \(\sigma\in\Gamma\) is a local monodromy of cycle
type \(2^4 1^4\). Among the four sheets fixed by \(\sigma\), the
one giving the marked point is the unique sheet fixed by every
element of \(C_\Gamma(\sigma)\).
\end{lemma}

\begin{proof}
By Proposition~\ref{prop:coxeter}, we may also label the sheets
by the twelve short root lines.
Note that a long root reflection, say the one interchanging
\(e_1\) and \(e_2\), interchanges only three pairs of sheets.
Hence we may assume that \(\sigma\) is induced by the reflection
\(s=s_{e_1}\). Its four fixed sheets are \([e_i]\), \(1\le i\le4\).
By Lemma~\ref{lem:basefree}, the marked point corresponds to
\([e_1]\), the only one fixed with negative sign.

We claim that \(C_\Gamma(\sigma)\) fixes \([e_1]\). In fact,
the kernel of \(W(F_4)\to\Gamma\) is \(\{I,-I\}\), since each
element of the kernel fixes the four coordinate lines and
\([1:1:1:1]\). Thus if \(g\in W(F_4)\) induces an element of
\(C_\Gamma(\sigma)\), then
\[
                         gsg^{-1}=\pm s.
\]
Taking traces and noting that \(\tr s=2\), we get
\(gsg^{-1}=s\). Hence \(g\) preserves the negative eigenline
of \(s\), proving the claim. The permutations of
\(e_2,e_3,e_4\) commute with \(s\) and act transitively on the other three fixed sheets. This proves uniqueness.
\end{proof}

\Needspace{10\baselineskip}
\begin{proposition}\label{prop:recognition}
Let \(r\ge3\) and let \((X,D)\) be a general member of the
reduced family. Then for some \(L\in\mathcal U\), in suitable
coordinates on \(\mathbb P^2\) and \(\mathbb P^1\),
we have
\[
            X=X_L,\qquad D=D_L,\qquad h=H/P,\qquad V=V_L.
\]
Here \(V\) is the reduced pencil and \(V_L\) is the pencil
defined in \eqref{eq:desboves-pencil}.
\end{proposition}

\begin{proof}
By Lemma~\ref{lem:recognition-hesse}, we may assume that
\(X=X_L\). Choosing a suitable coordinate on \(\mathbb P^1\),
we get \(h=[H:P]|_{X_L}\). We first determine \(D\).

It follows from Proposition~\ref{prop:coxeter} and
Lemma~\ref{lem:intrinsic-marking} that the four fibers of type
\(2^4 1^4\) each contain exactly one point of \(D\).
In particular, for a fixed \(L\) there are only finitely many
choices of \(D\). Hence over any proper algebraic subset of
\(\mathcal U\) these marked curves form a family of dimension
at most one. Since the reduced family has dimension two by
Proposition~\ref{prop:descent}, we may take \(L\) general.

By Proposition~\ref{prop:desboves}, \(V_L\) is reduced. For a
fiber of type \(2^4 1^4\), denote its local monodromy by \(\sigma\).
Since the covering is the same for the two pencils, so is the
permutation group \(\Gamma\). By Lemma~\ref{lem:intrinsic-marking},
in either case the marked point corresponds to the unique sheet
fixed by every element of \(C_\Gamma(\sigma)\). Hence \(D=D_L\).

Take a basis \(q_0,q_1\) of \(V\) with \(h=q_1/q_0=H/P\).
It follows that
\[
                      \frac{q_0}{P/\ell}=\frac{q_1}{H/\ell}.
\]
As \(H\) and \(P\) have no common zero on \(X_L\), neither do
\(P/\ell,H/\ell\) as sections of \(2K_X+D\). Thus at each point
at least one of the two quotients is holomorphic. The function so
defined on \(X_L\) is constant by compactness. Hence \(V=V_L\).
\end{proof}

\Needspace{10\baselineskip}

\section{Proof of Theorem~\ref{thm:classification}}\label{sec:global}

Fix a general point \(X\in N\) and consider the covering
\(f:X\to Y\) given by Lemma~\ref{lem:factor-pencil}. We have \(V=f^*V_Y\).
In order to apply the covering construction, we first show that
\(f\) is compatible with the markings.

\subsection{Covering constructions}\label{subsec:covering}

Let \(d=\deg f\) and let \(e_p\) be the local degree of \(f\) at
\(p\). Denote by \(D_{\mathrm{eff}}\) and \(D_Y\) the reduced
divisors of the poles of \(V\) and \(V_Y\), respectively.
By \eqref{eq:pullback-order}, we have
\[
        f^{-1}(D_Y)\setminus R_f=D_{\mathrm{eff}}\subseteq D_X,
\]
where \(R_f\) denotes the set of ramification points of \(f\).
Denoting \(B_f=f(R_f)\), we only need to show that
\(B_f\cup f(D_X)\subseteq D_Y\). For this purpose we consider the
poles of \(f_*q\) for \(q\in Q(X,D_X)\).

\Needspace{4\baselineskip}
\begin{lemma}\label{lem:trace-pole}
For any \(p_0\in (B_f\cup f(D_X))\setminus D_Y\), there exists
\(q\in Q(X,D_X)\) such that \(f_*q\) has a simple pole at \(p_0\)
and is holomorphic on \(Y\setminus(D_Y\cup\{p_0\})\).
\end{lemma}

\begin{proof}
Let \(J\) and \(R\) be the parts of the ramification divisor of \(f\)
over \(Y\setminus D_Y\) and \(D_Y\), respectively. Put
\[
          \mathcal L=K_X^{\otimes2}(D_{\mathrm{eff}}-J).
\]
For \(p\in f^{-1}(D_Y)\), either \(e_p=1\) and
\(p\in D_{\mathrm{eff}}\), or \(e_p\ge2\) and \(2(e_p-1)\ge e_p\).
Hence \(f^*D_Y\le2(R+D_{\mathrm{eff}})\). By Riemann--Hurwitz,
\[
 \begin{aligned}
    2\deg(\mathcal L\otimes K_X^{-1})
       &=2d\deg K_Y+2\deg(R+D_{\mathrm{eff}})\\
       &\ge d\deg\bigl(K_Y^{\otimes2}(D_Y)\bigr)>0,
 \end{aligned}
\]
where the last inequality follows from \(\dim V_Y=2\).
Hence \(H^1(X,\mathcal L)=0\) by Serre duality.

Take \(p\in R_f\cup D_X\) such that \(f(p)=p_0\). By the above
vanishing, we can find
\[
       q\in H^0(X,\mathcal L(p))\setminus H^0(X,\mathcal L).
\]
Since the multiplicity of \(J\) at \(p\) is \(e_p-1\), we have
\(\ord_p q=e_p-2\). Note that \(p\in D_X\) if \(e_p=1\).
Hence \(q\in Q(X,D_X)\).

For any \(x\ne p\) with \(f(x)\notin D_Y\), we have
\(\ord_x q\ge e_x-1\). Hence by \eqref{eq:trace-local}, the
only polar term of \(f_*q\) outside \(D_Y\) is the simple pole
at \(p_0\) coming from \(p\).
\end{proof}

Recall that \(h=h_Y\circ f\). Choosing \(q_{0,Y}\) general, we
may assume that \(h_Y^{-1}(\infty)\) is disjoint from
\(B_f\cup f(D_X)\cup D_Y\). Let \(q\in Q(X,D_X)\) and put
\(q_0=f^*q_{0,Y}\). Then \(P_Xq=(u_q\circ h)q_0\) for some
affine function \(u_q\).

Now take a disk of ordinary values of \(h_Y\) disjoint from
\(h_Y(B_f\cup f(D_X))\). On the \(i\)-th inverse branch of
\(h_Y\), write
\[
    q_{0,Y}=a_i(t)^2\,dt^2,\qquad f_*q=\tau_i(t)\,dt^2,\qquad
    c_i(t)=\frac{\tau_i(t)}{a_i(t)}.
\]
Note that on the \(d\) sheets of \(h\) lying over this branch,
we can take the same square root \(a_i(t)\,dt\) of \(q_0\).
By the definition of \(f_*q\), the sum of the coefficients of
\(q\) on these sheets is \(\tau_i(t)\). Thus, summing first over
these \(d\) sheets in the polarized form of \eqref{eq:projection},
we obtain
\begin{equation}\label{eq:grouped-trace}
          \langle c(t)-d\,u_q(t)a(t),a(w)\rangle=0
\end{equation}
for any \(t,w\) in the disk. Fixing \(w\), we can continue
\eqref{eq:grouped-trace} in \(t\) to a slit neighborhood of each
exceptional value.

\Needspace{4\baselineskip}
\begin{proposition}\label{prop:compatibility}
The covering \(f\) is compatible with the markings. Moreover, if
\(r=1\), then \(Y\) is a sphere with five marked points and
\(V_Y=Q(Y,D_Y)\).
\end{proposition}

\begin{proof}
When \(r=1\), we have \(\deg h_Y=1\) and \(Y\simeq\mathbb P^1\).
In this case there is only one term in \eqref{eq:grouped-trace},
which gives
\[
               f^*(f_*q)=dP_Xq,\qquad q\in Q(X,D_X).
\]
Since \(P_Xq\in f^*V_Y\), we have \(f_*q\in V_Y\). Hence
\(f_*q\) has no pole outside \(D_Y\). By Lemma~\ref{lem:trace-pole},
\(B_f\cup f(D_X)\subseteq D_Y\).

Conversely, let \(\eta\in Q(Y,D_Y)\). By
Lemma~\ref{lem:reduced-projection}, we can take \(q=f^*\eta\).
Then \(d\eta=f_*q\in V_Y\). Thus
\(Q(Y,D_Y)=V_Y\) and \(\deg D_Y=3+\dim V_Y=5\).

For \(r\ge2\), suppose that there exists a point
\(p_0\in(B_f\cup f(D_X))\setminus D_Y\). Applying
Lemma~\ref{lem:trace-pole}, we can choose \(q\) such that
\(p_0\) is the only pole of \(f_*q\) outside \(D_Y\).

Let \(t_0=h_Y(p_0)\) and \(z=t-t_0\). By
Lemma~\ref{lem:basefree}, \(q_{0,Y}\) is regular and nonzero
at \(p_0\), and the local degree of \(h_Y\) is at most two.
As the pole of \(f_*q\) at \(p_0\) is simple, in a suitable
coordinate \(v\) we have
\[
      z=v^e,\qquad e\in\{1,2\},\qquad
      \frac{f_*q}{\sqrt{q_{0,Y}}}
          =\left(\frac{C}{v}+O(1)\right)dv,\quad C\ne0.
\]
Dividing by \(dt=e v^{e-1}dv\), we get
\(z c_i(t)\to\pm C/e\) on the \(e\) sheets meeting at \(p_0\).

We claim that \(c_i(t)=O(|z|^{-1/2})\) on the remaining sheets.
In fact, at any other unmarked point over \(t_0\), the form
\(f_*q/\sqrt{q_{0,Y}}\) is regular and \(h_Y\) has local degree
at most two. At a marked point, \(t\) is a local coordinate,
\(q_{0,Y}\) has a simple pole and \(f_*q\) has at most a simple
pole. This proves the claim. Moreover, by Lemma~\ref{lem:basefree},
we have \(a(t)=O(|z|^{-1/2})\).

For any fixed \(w\) in the disk, multiplying
\eqref{eq:grouped-trace} by \(z\) and letting \(t\to t_0\), we get
\[
             \left\langle\lim_{t\to t_0}z c(t),a(w)\right\rangle=0.
\]
For \(e=1\) this implies that one of the \(a_i\)'s vanishes
identically. For \(e=2\) it implies that two of them are
proportional. Both cases contradict the reduction of the pencil.
\end{proof}

\Needspace{10\baselineskip}
\subsection{The cotangent norm and the monodromy group}\label{subsec:norm}

Let \(N\) and \(\widetilde N\) be two totally geodesic complex
surfaces in Teichm\"uller spaces. By Section~\ref{subsec:disks},
a biholomorphism between them induces a complex linear isometry
of the cotangent spaces with respect to the \(L^1\)-norm.

\Needspace{4\baselineskip}
\begin{lemma}\label{lem:norm-kernel}
Let \(q_0,q_1\) and \(\widetilde q_0,\widetilde q_1\) be corresponding
bases under a complex linear isometry of two cotangent spaces.
On a common disk of ordinary values, the correspondence
\(a(y)\mapsto\widetilde a(y)\) between the square-root vectors
extends to a unitary map \(U\) between their spans.
\end{lemma}

\begin{proof}
Let \(h=q_1/q_0\) and \(\widetilde h=\widetilde q_1/\widetilde q_0\).
Note that \(\int_X|h|\,|q_0|=\|q_1\|_1<\infty\), and similarly
for \(\widetilde h\). Since the two bases correspond under an
isometry, for any \(\lambda\in\mathbb C\) we have
\[
     \int_X |1+\lambda h|\,|q_0|
     =\|q_0+\lambda q_1\|_1
     =\int_{\widetilde X}|1+\lambda\widetilde h|\,|\widetilde q_0|.
\]
By Rudin's equimeasurability theorem \cite[Theorem~1]{Rudin}
with \(p=1\), we have
\(h_*|q_0|=\widetilde h_*|\widetilde q_0|\).

On a common disk of ordinary values, the density of each measure is the sum
of the squared moduli of the corresponding square roots. Hence, by continuity,
\(\|a(y)\|^2=\|\widetilde a(y)\|^2\) on the disk. By polarization, we get
\[
       \langle a(y),a(w)\rangle
           =\langle\widetilde a(y),\widetilde a(w)\rangle.
\]
Hence corresponding linear combinations have the same norm.
Choose \(y_1,\ldots,y_r\) such that the vectors \(a(y_i)\) form a basis.
Let \(U\) be the linear map taking \(a(y_i)\) to \(\widetilde a(y_i)\) for each \(i\).
This is an isometry. Since the two families satisfy the same linear relations, we have
\(\|\widetilde a(y)-Ua(y)\|^2=0\) for any \(y\) in the disk. Thus \(U\) is onto.
\end{proof}

\Needspace{7\baselineskip}
\begin{proposition}\label{prop:invariant}
Let \(X\in N\) and \(\widetilde X\in\widetilde N\) be general
points. Suppose that \(T:Q_XN\to Q_{\widetilde X}\widetilde N\)
is a complex linear isometry for the \(L^1\)-norm. Then for any
two general bases corresponding under this isometry, the two
square-root representations are unitarily equivalent and the
finite signed branch values are the same.

In particular, from the \(L^1\)-norm on \(Q_XN\) we can recover
\(r\), the conjugacy class of the projective monodromy group and
the finite signed branch values up to a M\"obius transformation.
\end{proposition}

\begin{proof}
Choose a basis \(q_0,q_1\) of \(Q_XN\) and write
\(\widetilde q_i=Tq_i\), \(i=0,1\). By excluding finitely many
directions in the first pencil, we may assume that \(q_0\)
and \(\widetilde q_0\) are both general.

Let \(U\) be given by Lemma~\ref{lem:norm-kernel}. Take a loop
\(\gamma\) based in the common disk and avoiding the exceptional
values of the two pencils. By analytic continuation of
\(Ua(y)=\widetilde a(y)\) along this loop, we get
\[
                (UM_\gamma-\widetilde M_\gamma U)a(y)=0.
\]
Letting \(y\) run through the points chosen in the proof of the
preceding lemma, we get \(\widetilde M_\gamma=UM_\gamma U^{-1}\).
Taking \(\gamma\) around each exceptional value proves the first assertion.

We now change the general basis. If
\(\widetilde y=(ay+b)/(cy+d)\), the square-root coefficients
are multiplied by \((cy+d)^{5/2}/(ad-bc)\). The calculation in
Section~\ref{subsec:rotations} also applies to \(r=1\).
Since continuation of this factor can only change its sign,
the projective monodromy group remains unchanged.

For \(c=0\) the factor is constant. For \(c\ne0\) it changes
sign on going around either \(-d/c\) or \(\infty\). By our
choice of bases the local monodromies at these two points
are \(I\) and \(-I\), respectively. In the new coordinate we thus have
\(-I\) at \(\widetilde y=\infty\) and \(I\) at
\(\widetilde y=a/c\). Hence the finite signed branch values
undergo the same M\"obius transformation.
\end{proof}

\Needspace{10\baselineskip}
\begin{proof}[Proof of Theorem~\ref{thm:classification}]
Let \(X\) be a general point of \(N\). By
Lemma~\ref{lem:factor-pencil}, \(Q_XN=f^*V_Y\) for a covering
\(f:X\to Y\).

\smallskip
We first show that \(N=f^*(M)\) for one
of the five surfaces \(M\) in the theorem.

By Proposition~\ref{prop:compatibility}, \(f\) is compatible
with the markings. If \(r=1\), then
\(\mathcal T(Y,D_Y)=\mathcal T_{0,5}\) and \(V_Y=Q(Y,D_Y)\).
If \(r=2\), then \((Y,D_Y)\) belongs to one of the three
dihedral loci by Proposition~\ref{prop:dihedral}. If \(r\ge3\),
it follows from Propositions~\ref{prop:coxeter}
and~\ref{prop:recognition} that \((Y,D_Y)\) belongs to the
Desboves locus and \(V_Y\) is given by \eqref{eq:desboves-pencil}.

Let \(M=\mathcal T_{0,5}\) if \(r=1\). Otherwise let \(M\)
be the lift of the corresponding locus through \(Y\). By
Lemma~\ref{lem:choice-of-lift}, any two such lifts are
biholomorphic. Since \(X\mapsto Y\) has rank two by
Proposition~\ref{prop:descent}, we may assume that \(Y\) is
general in \(M\). Thus \(Q_YM=V_Y\).

Since \(f\) is compatible with the markings, it induces a
holomorphic isometric embedding
\(f^*:\mathcal T(Y,D_Y)\to\mathcal T_{g,n}\)
by \cite[Appendix~A]{BS}. Recall that \(f^*(Y)=X\) and
\(f^*(\Delta_\eta)=\Delta_{f^*\eta}\) for any nonzero
\(\eta\in Q_YM\). As \(f^*Q_YM=f^*V_Y=Q_XN\), we have
\[
       f^*(M)=\bigcup_{0\ne\eta\in Q_YM}\Delta_{f^*\eta}
             =\bigcup_{0\ne q\in Q_XN}\Delta_q=N.
\]

Now we show that no two of the five surfaces are biholomorphic.
For this purpose we compute the order of the projective
monodromy group \(\overline G\) at a general point of each surface.

For \(\mathcal T_{0,5}\), we have
\(K_X^{\otimes2}(D_X)\simeq\mathcal O_{\mathbb P^1}(1)\).
Thus \(h\) has only one sheet and \(|\overline G|=1\).
By Lemma~\ref{lem:dihedral-pencil}, this order is \(2m\) for
\(N_{2m,m}\). For \(N_{F_4}\), it is
\(|W(F_4)/\{I,-I\}|=576\) by Proposition~\ref{prop:desboves}.
Hence
\[
\begin{array}{c|ccccc}
 & \mathcal T_{0,5} & N_{6,3} & N_{8,4} & N_{10,5} & N_{F_4}\\ \hline
 r & 1 & 2 & 2 & 2 & 4 \\
 |\overline G| & 1 & 6 & 8 & 10 & 576
\end{array}.
\]
If two of these surfaces were biholomorphic, we could choose a
general point of one whose image is general in the other. By
Proposition~\ref{prop:invariant}, the two groups would have the
same order, a contradiction.
\end{proof}

\section{Bounded realizations and local convexity}\label{sec:bounded}

Let \(N\) be as in Theorem~\ref{thm:classification}. Recall
from Section~\ref{subsec:disks} that \(N\) is contractible.

\subsection{A family of Teichm\"uller disks}

In order to obtain bounded realizations of the three dihedral
surfaces, we first give the following lemma.

\Needspace{4\baselineskip}
\begin{lemma}\label{lem:horizontal}
Let \(p:N\to\Delta\) be a holomorphic submersion and put
\(S=p^{-1}(0)\). Suppose that there is a homeomorphism
\[
 H:\Delta\times S\longrightarrow N,\qquad
 p(H(t,x))=t,\qquad H(0,x)=x,
\]
such that \(H(\cdot,x)\) is holomorphic for each \(x\in S\).
Then \(N\) is biholomorphic to a bounded domain in \(\mathbb C^2\).
\end{lemma}

\begin{proof}
Since \(N\) is contractible, so is \(S\). By the Bers embedding
\cite{Bers}, the bounded holomorphic functions on \(S\) separate
points. Hence, by the uniformization theorem, there exists a
biholomorphic map \(f_0:\Delta\to S\).

Applying \cite[Lemma~2.6]{Chirka} to \(H\) and \(f_0\), we get
a holomorphic motion \(\psi_t\) of \(\mathbb C\) and a holomorphic
covering
\[
 f:\Omega\longrightarrow N,\qquad
 \Omega=\{(t,w):t\in\Delta,\ w\in\psi_t(\Delta)\},
\]
satisfying \(f(t,\psi_t(z))=H(t,f_0(z))\) for \(z\in\Delta\).
It follows that \(f\) is one-to-one.

By the normalization in \cite[Lemma~2.6]{Chirka}, \(\psi_t(0)=0\)
and \(\psi_t(z)\) is holomorphic in \((t,z)\) for \(|z|>1\).
Since each \(\psi_t\) is a homeomorphism of \(\mathbb C\) and
is univalent near infinity,
\[
             a(t)=\lim_{z\to\infty}\frac{\psi_t(z)}{z}
\]
is nonzero and is holomorphic in \(t\) by Cauchy's formula.
The function
\[
       F_t(\zeta)=\frac{a(t)}{\psi_t(1/\zeta)}=\zeta+O(\zeta^2)
\]
extends to a univalent function on \(\Delta\). By the Koebe
one-quarter theorem, \(\tfrac14\Delta\subset F_t(\Delta)\).
If \(0\ne w\in\psi_t(\Delta)\), then \(F_t\) omits \(a(t)/w\).
Hence \(|w/a(t)|\le4\). Thus \((t,w)\mapsto(t,w/a(t))\) maps
\(\Omega\) biholomorphically onto a bounded domain in \(\mathbb C^2\).
\end{proof}

We construct \(p\) using periods of abelian differentials.
Fix a finite topological covering branched only over marked
points, possibly the identity. For \(X\in N\), let
\(\pi_X:Y_X\to X\) be the induced holomorphic map.
The markings identify the spaces \(H^1(Y_X,\mathbb R)\).

\Needspace{4\baselineskip}
\begin{lemma}\label{lem:plane-extension}
Let \(V\) be a fixed real plane in \(H^1(Y_X,\mathbb R)\).
Suppose that on a nonempty open subset of \(N\) we have
\begin{equation}\label{eq:period-line}
 V_{\mathbb C}\cap H^{1,0}(Y_X)=\mathbb C\omega_X,\qquad
      0\ne\omega_X^2\in\pi_X^*Q_XN.
\end{equation}
Then \eqref{eq:period-line} holds on \(N\), and the lines
\(\mathbb C\omega_X\) vary holomorphically with \(X\).
\end{lemma}

\begin{proof}
The natural map
\[
       V_{\mathbb C}\longrightarrow H^1(Y_X,\mathbb C)/H^{1,0}(Y_X)
\]
has rank at most one on an open set. Hence it has rank at most
one everywhere. Since \(V\) is real and
\(H^{1,0}(Y_X)\cap H^{0,1}(Y_X)=0\), its rank is exactly one.
Thus its kernels form a holomorphic line bundle \(\mathcal L\).

It remains to show that \(\omega_X^2\in\pi_X^*Q_XN\).
Let \(\mathcal Q\) be the bundle of quadratic differentials on
\(Y_X\) with at most simple poles on \(\pi_X^{-1}(D_X)\) and let
\(\mathcal V\) be its holomorphic subbundle with fiber \(\pi_X^*Q_XN\).
By \eqref{eq:period-line}, the holomorphic map
\[
       \mathcal L^{\otimes2}\longrightarrow\mathcal Q/\mathcal V,
       \qquad \omega_X\otimes\omega_X\longmapsto
       \omega_X^2\bmod\pi_X^*Q_XN
\]
vanishes on a nonempty open subset of \(N\). Hence it vanishes
on \(N\), which completes the proof.
\end{proof}

\Needspace{4\baselineskip}
\begin{proposition}\label{prop:plane}
If \(V\) satisfies the assumptions of Lemma~\ref{lem:plane-extension},
then \(N\) is biholomorphic to a bounded domain in \(\mathbb C^2\).
\end{proposition}

\begin{proof}
Fix \(X_0\in N\) and put \(v=[\omega_{X_0}]\). The classes
\(v,\bar v\) form a basis of \(V_{\mathbb C}\). If
\([\omega_X]=av+b\bar v\), then
\[
  0<i\int_{Y_X}\omega_X\wedge\overline{\omega_X}
    =(|a|^2-|b|^2)i\int_{Y_{X_0}}
                 \omega_{X_0}\wedge\overline{\omega_{X_0}}.
\]
Thus \(|b|<|a|\). By Lemma~\ref{lem:plane-extension}, the map
\(p:N\to\Delta\) given by \(p(X)=b/a\) is holomorphic.
We normalize \(\omega_X\) so that
\[
                     [\omega_X]=v+p(X)\bar v.
\]

Let \(\pi_X^*q_X=\omega_X^2\), where \(q_X\in Q_XN\), and
denote the Teichm\"uller disk generated by \(q_X\) by
\(\mathcal D(X)\). We compute the restriction of \(p\) to
\(\mathcal D(X)\). Take a local coordinate \(z\) with
\(\omega_X=dz\). For \(s\in\Delta\), denote by \(X_s\) the
point given by \(z\mapsto z+s\bar z\). Integrating the
corresponding one-form \(\omega'_s=d(z+s\bar z)\) on \(Y_{X_s}\)
along the marked cycles, we get
\[
  [\omega'_s]=[\omega_X]+s[\overline{\omega_X}]
       =(1+s\overline{p(X)})v+(p(X)+s)\bar v.
\]
It follows from \eqref{eq:period-line} that \(\omega'_s\)
is a multiple of \(\omega_{X_s}\). Comparing the coefficients,
we have
\[
       \omega'_s=(1+s\overline{p(X)})\omega_{X_s},\qquad
       p(X_s)=\frac{p(X)+s}{1+s\overline{p(X)}}.
\]

Thus \(p\) maps \(\mathcal D(X)\) biholomorphically onto
\(\Delta\) and is a submersion. Moreover, since \(\omega'_s\)
and \(\omega_{X_s}\) differ by a constant factor,
\(\mathcal D(X_s)=\mathcal D(X)\).

Put \(S=p^{-1}(0)\). Taking \(s=-p(X)\), we see that
\(\mathcal D(X)\) meets \(S\) at the unique point \(X_{-p(X)}\).
For \(X\in S\), we have \(p(X_t)=t\). Thus, setting \(H(t,X)=X_t\), we get
a continuous bijection of \(\Delta\times S\) onto \(N\), since
the Teichm\"uller deformation depends continuously on \(q_X\).
By invariance of domain, \(H\) is a homeomorphism. As \(H(\cdot,X)\)
is holomorphic for any \(X\in S\), the result follows from
Lemma~\ref{lem:horizontal}.
\end{proof}

\Needspace{9\baselineskip}
\subsection{The three dihedral surfaces}

We now verify \eqref{eq:period-line} for \(N_{2m,m}\),
\(m=3,4,5\). For this purpose we need the following formula.

\Needspace{4\baselineskip}
\begin{lemma}\label{lem:period-count}
Suppose that \(Z\to\mathbb P^1\) is a connected Galois covering
with group \(G\). For each branch value \(y_j\), let \(I_j\)
denote the stabilizer of a point over \(y_j\). If \(E\) is a
complex representation of \(G\) and \(E^G=0\), then
\[
 \dim_{\mathbb C}\Hom_G(E,H^1(Z,\mathbb C))
       =\sum_j\codim_E E^{I_j}-2\dim E.
\]
\end{lemma}

\begin{proof}
Take a triangulation of \(\mathbb P^1\) such that all the
branch values are vertices and lift it to \(Z\). Denote the
resulting cochain complex by \(C^\bullet(Z,\mathbb C)\).
In computing the Euler characteristic of
\(\Hom_G(E,C^\bullet(Z,\mathbb C))\), each simplex downstairs
contributes \(\dim E\), with the usual sign, except for the
vertices \(y_j\). By Frobenius reciprocity the contribution at
\(y_j\) is \(\dim E^{I_j}\). Thus the Euler characteristic is
\(2\dim E-\sum_j\codim_E E^{I_j}\). Since \(G\) acts trivially
on \(H^0\) and \(H^2\), the result follows from \(E^G=0\).
\end{proof}

For a general point \(X\) of \(N=N_{2m,m}\), let \(h\) be the
map of degree \(m\) in Lemma~\ref{lem:dihedral-pencil}. Then
\[
 Q_XN=\operatorname{span}\{q_0,hq_0\},\qquad
 \operatorname{div}(q_0)=h^*(\infty)-D_X.
\]
By this lemma and Proposition~\ref{prop:descent}, the
projective monodromy group has order \(2m\) after reduction.
It follows from Lemma~\ref{lem:dihedral-order} that the degree
of the reduced map is also \(m\). Hence the pencil is reduced.

By Lemma~\ref{lem:dihedral-order}, we can choose \(j\) such
that \(M_j=R^{k_j}s\) with \(k_j\) odd. Let \(a\) be the
corresponding branch value. Put
\[
            q=(h-a)q_0,\qquad \operatorname{div}(q)=h^*(a)-D_X.
\]
As \(f_j^+=0\), all the unramified points over \(a\) belong to
\(D_X\) and cancel in the above difference. The other points of
\(h^*(a)\) are unmarked and have multiplicity two. Thus every zero
of \(q\) is double. On the orientation cover \(\pi:Y\to X\) of \(q\),
write \(\pi^*q=\omega^2\) as in Section~\ref{subsec:pullbacks}.
It follows that \(\pi\) can ramify only over marked points. In case
\(q\) is a square, we put \(Y=X\) and \(\pi=\operatorname{id}_X\).

\Needspace{6\baselineskip}
\begin{lemma}\label{lem:dihedral-plane}
As \(X\) varies near a general point of \(N\), the real plane
\[
  V=\operatorname{span}_{\mathbb R}
      \{\operatorname{Re}[\omega],\operatorname{Im}[\omega]\}
       \subset H^1(Y,\mathbb R)
\]
does not depend on \(X\) under the Gauss--Manin identification.
\end{lemma}

\begin{proof}
Denote by \(Z\) the Galois closure of \(h\circ\pi\) and by \(G\)
its group. Let \(Y=Z/J\) and \(p:Z\to Y\) be the quotient map.
Write \(\alpha=p^*\omega\). Denote by \(A\) the subspace of \(H^{1,0}(Z)\)
spanned by the translates of \(\alpha\) under \(G\).

A linear form on \(S\) is determined by its values on the vectors
\(a(y)\). Since \(q=(h-a)q_0\), the translates of \(\alpha\) are
locally given by \(\pm\sqrt{y-a}\,a_i(y)\,dy\), \(1\le i\le m\). Hence
\[
 S^*\longrightarrow A,\qquad
        \ell\longmapsto\sqrt{y-a}\,\ell(a(y))\,dy
\]
is an isomorphism. Denote by \(\chi\) the character given by
continuation of \(\sqrt{y-a}\) in the complement of the six signed
branch values in the plane. The above formula identifies the
representation on \(A\) with \(S^*\otimes\chi\). As \(\chi\) takes
values in \(\{1,-1\}\), we see from Lemma~\ref{lem:real} that
\(A\) is irreducible and \(\bar A\simeq A\).

To determine the \(J\)-invariant forms in \(A\), take \(i\)
such that \(k_i\) is even. By Lemma~\ref{lem:dihedral-order},
there is a sheet fixed by \(M_i\) with positive sign. The corresponding
point of \(X\) is unmarked and \(h\) is unramified there.
Consequently \(\pi\) is unramified there as well.

Fix \(z\in Z\) over this point and write its stabilizer in
\(G\) as \(G_z\). As \(h\circ\pi\) is unramified at \(p(z)\), the
local degrees at \(z\) of \(Z\to\mathbb P^1\) and \(Z\to Y\)
coincide. Hence \(|G_z|=|G_z\cap J|\) and \(G_z\subseteq J\).
Since \(i\ne j\), \(G_z\) acts on \(A\) by a reflection.
It follows that
\[
               \mathbb C\alpha\subseteq A^J\subseteq A^{G_z}
                                  =\mathbb C\alpha.
\]

Note that \(\chi\) makes the monodromy at \(\infty\) trivial
and changes \(M_j\) to \(-M_j\) at \(a\). Since \(\dim A=2\),
\(-M_j\) is again a reflection. Each of the six finite branch
values contributes one to the sum in Lemma~\ref{lem:period-count}.
Hence the multiplicity of \(A\) in \(H^1(Z,\mathbb C)\) is
\(6-2\dim A=2\). Since \(A\subset H^{1,0}(Z)\) and \(\bar A\simeq A\),
the whole isotypic component is given by \(W=A\oplus\bar A\).

Under the identification given by \(p^*\), we have
\[
       V_{\mathbb C}=\mathbb C[\omega]\oplus\mathbb C[\bar\omega]
              =A^J\oplus\bar A^J=W^J.
\]
As \(X\) varies in a small neighborhood, we identify the actions
of \(G\) and \(J\) on cohomology by isotopy. Since the character
of \(A\) varies continuously and there are only finitely many
possibilities, it is constant. Hence the isotypic component
\(W\) and consequently \(W^J\) are independent of the point.
\end{proof}

\Needspace{6\baselineskip}
\begin{proposition}\label{prop:bounded-dihedral}
Each of \(N_{6,3},N_{8,4}\) and \(N_{10,5}\) is biholomorphic
to a bounded domain in \(\mathbb C^2\).
\end{proposition}

\begin{proof}
Let \(X_0\) be a general point of \(N=N_{2m,m}\), \(m=3,4,5\).
As \(\pi\) is branched only over marked points, the marking
determines a covering \(\pi_X:Y_X\to X\) for each \(X\in N\).
Near \(X_0\) we get the orientation covers considered above.
Let \(V\) be as in Lemma~\ref{lem:dihedral-plane}. By the Hodge
decomposition, \(V_{\mathbb C}\cap H^{1,0}(Y_X)=\mathbb C[\omega]\).
Together with \(\omega^2=\pi_X^*q\), this gives \eqref{eq:period-line}.
Since \(N\) is contractible, we can extend \(V\) to \(N\) by parallel
transport. Now the result follows from Proposition~\ref{prop:plane}.
\end{proof}

\Needspace{10\baselineskip}
\subsection{The Desboves surface}

Recall that \(\mathcal U\) consists of all lines \(L\) such that
\(X_L\) is smooth, as in Lemma~\ref{lem:hesse-parameter}.

\Needspace{4\baselineskip}
\begin{lemma}\label{lem:des-cover}
The universal cover of \(\mathcal U\) is biholomorphic to \(N_{F_4}\).
\end{lemma}

\begin{proof}
Order the four points of \(D_L\) and choose a full symplectic
level-\(l\) structure, \(l\ge3\). On a connected component
\(\mathcal U'\) of the resulting finite unramified cover,
the map \(\Psi:\mathcal U'\to\mathcal M_{3,4}[l]\) is a proper
immersion by Lemmas~\ref{lem:hesse-smooth} and~\ref{lem:proper-des}.

Let \(\mathcal U''\) be a connected component of the pullback
of \(\mathcal T_{3,4}\to\mathcal M_{3,4}[l]\) by \(\Psi\).
Then \(\mathcal U''\to\mathcal T_{3,4}\) is also a proper
immersion. By Lemma~\ref{lem:choice-of-lift}, we may assume
that near a general point its image lies in \(N_{F_4}\).
Since \(N_{F_4}\) is closed, the same holds on \(\mathcal U''\)
by the identity theorem.

Thus \(\mathcal U''\to N_{F_4}\) is a proper local
biholomorphism and hence a covering. As \(N_{F_4}\) is simply
connected, this map is biholomorphic, which proves the lemma.
\end{proof}

\Needspace{8\baselineskip}
\begin{proposition}\label{prop:bounded-des}
The surface \(N_{F_4}\) is biholomorphic to a bounded domain
in \(\mathbb C^2\).
\end{proposition}

\begin{proof}
Consider the holomorphic map
\[
 \mathcal U\longrightarrow\mathbb C\setminus\{0,1\},\qquad
 [A:B:C]\longmapsto\frac{A^3-C^3}{B^3-C^3}.
\]
The fiber over \(\lambda\) is the smooth cubic
\[
                  A^3-\lambda B^3+(\lambda-1)C^3=0
\]
with the nine points \(A^3=B^3=C^3\) removed. These points give
nine disjoint sections of the proper smooth family of cubics.

Thus \(\mathcal U\) is a holomorphic family of Riemann surfaces of type
\((1,9)\) over the three-punctured sphere. By the simultaneous
uniformization in \cite[\S4.2]{IN}, its universal cover is
biholomorphic to a bounded domain in \(\mathbb C^2\).
Now the assertion follows from Lemma~\ref{lem:des-cover}.
\end{proof}

\Needspace{4\baselineskip}
\begin{proof}[Proof of Theorem~\ref{thm:bounded}]
The assertion for \(\mathcal T_{0,5}\) follows from the Bers
embedding \cite{Bers}. The other four cases follow from
Propositions~\ref{prop:bounded-dihedral} and~\ref{prop:bounded-des}.
\end{proof}

\begin{proof}[Proof of Corollary~\ref{cor:all-dimensions}]
For \(d=0,1\), \(N\) is a point or a Teichm\"uller disk.
For \(d=2\), apply Theorems~\ref{thm:classification}
and~\ref{thm:bounded}. For \(d\ge3\), \(N\) is biholomorphic
to a Teichm\"uller space by Jia \cite[Theorem~1.1]{Jia}.
The conclusion follows from the Bers embedding \cite{Bers}.
\end{proof}

\Needspace{8\baselineskip}
\subsection{Automorphism orbits}\label{subsec:orbits}

Let \(\Phi:D\to N\) be a biholomorphism of a bounded domain
\(D\subset\mathbb C^2\) onto \(N\). By Section~\ref{subsec:disks},
the Kobayashi distance on \(D\) satisfies
\(k_D(z,w)=d_T(\Phi(z),\Phi(w))\). Since \(N\) is closed and
closed balls in \(\mathcal T_{g,n}\) are compact, closed
Kobayashi balls in \(D\) are also compact.

\begin{lemma}\label{lem:isolated}
For a general point \(o\in D\), there exists a neighborhood \(U\)
of \(o\) such that \(U\cap(\operatorname{Aut}(D)\cdot o)=\{o\}\).
\end{lemma}

\begin{proof}
Let \(X=\Phi(o)\). For a general local frame of \(QN\) near
\(X\), order the finite signed branch values and send the first
three to \(0,1,\infty\) by a M\"obius transformation. Denote
the remaining coordinates by \(\beta\). By
Proposition~\ref{prop:descent}, \(\rank d\beta_X=2\). Hence
\(\beta\) is one-to-one near \(X\).

Suppose that \(\gamma_j(o)\to o\), where
\(\gamma_j\in\operatorname{Aut}(D)\). Put \(X_j=\Phi(\gamma_j(o))\).
Applying Proposition~\ref{prop:invariant} to the cotangent
isometry induced by \(\Phi\circ\gamma_j\circ\Phi^{-1}\), we see
that \(\beta(X_j)\) is obtained by reordering the branch values
at \(X\) and normalizing again. Since there are only finitely
many such tuples and \(\beta(X_j)\to\beta(X)\), we have
\(\beta(X_j)=\beta(X)\) and hence \(X_j=X\) for all large \(j\).
\end{proof}

Recall that \(p\in\partial D\) is called a \emph{local holomorphic
peak point} if for some ball \(B\) centered at \(p\), there exists
\(g\in\mathcal O(D\cap B)\cap C(\overline{D\cap B})\) with
\(g(p)=1\) and \(|g(z)|<1\) for any
\(z\in\overline{D\cap B}\setminus\{p\}\).

For a bounded realization of \(\mathcal T_{g,0}\), \(g\ge2\),
Pu and Wang \cite[Proposition~5.1]{PW} proved that each local
holomorphic peak point is an orbit accumulation point. For the
surface \(N\) we have the following result.

\Needspace{7\baselineskip}
\begin{lemma}\label{lem:orbit-peak}
Let \(p\in\partial D\) be a local holomorphic peak point.
Then there exists a sequence \(\gamma_j\in\operatorname{Aut}(D)\)
converging to \(p\) uniformly on compact subsets of \(D\).
\end{lemma}

\begin{proof}
Identify \(D\) with \(N\) by \(\Phi\). By Wright's theorem
\cite{Wright}, the image \(Z\) of \(N\) in moduli space is
a closed algebraic surface. Thus \(N\) is a lift of \(Z\).

Take \(B\) and \(g\) as above. Choose \(c<1\) sufficiently
close to \(1\) so that \(|g|<c\) on \(\overline{D\cap B}\cap\partial B\).
Then \(\max\{c,|g|\}\) on \(\overline D\cap B\) extends by
the constant \(c\) to a continuous function \(u\) on
\(\overline D\), plurisubharmonic on \(D\). Following
\cite[Lemma~6.3]{KLW}, put
\[
            v(z)=\sup_{\gamma\in\operatorname{Aut}(D)}
                         u(\gamma(z)),\qquad z\in D.
\]
By Cauchy's estimates and the uniform continuity of \(u\),
the functions \(u\circ\gamma\) are equicontinuous on compact
subsets of \(D\). Thus \(v\) is continuous and, by the submean
inequality, plurisubharmonic.

Since \(v\) is invariant, it is constant on each fiber over
\(Z^\circ\) by Lemma~\ref{lem:choice-of-lift}. Hence it induces
a bounded plurisubharmonic function on \(Z^\circ\), which extends
plurisubharmonically to a smooth projective compactification
of \(Z^\circ\). By the maximum principle this function is
constant. Thus \(v\) is constant on \(D\) by continuity. Letting
\(z\to p\) in \(u(z)\le v(z)\le1\), we obtain \(v\equiv1\).

Fix \(o\in D\) and choose \(\gamma_j\in\operatorname{Aut}(D)\)
such that \(u(\gamma_j(o))\to1\). As \(u\) takes the value
\(1\) only at \(p\), we have \(\gamma_j(o)\to p\). Passing to
a subsequence, we may assume that \(\gamma_j\to G\) locally
uniformly on \(D\). Near \(o\), \(g\circ\gamma_j\to g\circ G\).
Since \(g(G(o))=1\), the maximum principle gives \(g\circ G=1\)
near \(o\). Thus \(G=p\) near \(o\) and hence on \(D\).
\end{proof}

\Needspace{8\baselineskip}
\subsection{Local convexity}\label{subsec:local}

Suppose that \(U\) is an open ball centered at a point of
\(\partial D\) and that \(\Omega=D\cap U\) is convex.
Put \(M=\partial D\cap U=\partial\Omega\cap U\).

\begin{lemma}\label{lem:regular-peak}
There exists a local holomorphic peak point \(p\in M\) at which
\(\Omega\) has a unique supporting hyperplane.
\end{lemma}

\begin{proof}
For each positive integer \(m\), let \(E_m\) consist of all
\(p\in M\) such that \(p+\zeta v\in\partial\Omega\) for
\(|\zeta|\le1/m\) and some unit vector \(v\).
By compactness of the unit sphere, \(E_m\) is closed in \(M\).

Suppose that \(E_m\) contains a nonempty relatively open subset
\(M'\) of \(M\). Each point of \(M'\) is the center
of a nonconstant affine complex disk contained in \(M'\).
By \cite[Theorem~2]{KLPW}, after rescaling the second variable,
there exists a holomorphic map \(F:\Delta^2\to\Omega\) depending
nontrivially on this variable such that
\[
              \lim_{\rho\to1^-}F(\rho e^{i\theta},0)\in M'
\]
for a set of angles of positive measure. Along each of these rays,
\(F(\cdot,0)\) leaves every compact subset of \(D\). Thus
\[
 d_T\bigl(\Phi(F(0,0)),\Phi(F(\rho e^{i\theta},0))\bigr)
                \longrightarrow\infty\qquad(\rho\to1^-).
\]
Applying Tanigawa's theorem \cite[Theorem~1]{Tanigawa} in the
form of \cite[Theorem~2.2]{Antonakoudis} to \(\Phi\circ F\), we
get \(F(\zeta,s)=F(\zeta,0)\), a contradiction.

Since a convex function is differentiable almost everywhere,
the points of \(M\) admitting a unique supporting hyperplane
are dense. They also form a \(G_\delta\) set. In fact, for
\(j\ge1\) the points admitting two unit outer normals at distance
at least \(1/j\) form a closed set by compactness.

By Baire's theorem we can take \(p\notin\bigcup_m E_m\) with a unique
supporting hyperplane. No nonconstant affine complex disk in
\(\partial\Omega\) is centered at \(p\). Thus \cite[Lemma~2.1]{KLPW}
gives a peak function for \(\Omega\) at \(p\), which proves the
lemma since \(p\in U\).
\end{proof}

\Needspace{12\baselineskip}
We adapt the tangential translations of Kuai, Liu and Wu
\cite[\S7]{KLW} to the locally convex case.

\Needspace{5\baselineskip}
\begin{lemma}\label{lem:translations}
Let \(p\in M\) be a point at which \(\Omega\) has a unique
supporting hyperplane. If a sequence of automorphisms \(\gamma_j\)
of \(D\) converges to \(p\) uniformly on compact subsets of \(D\),
then each point of \(D\) is an accumulation point of its orbit.
\end{lemma}

\begin{proof}
Fix \(o\in D\) and let \(p_j=\gamma_j(o)\). As \(p_j\to p\),
we may assume that \(p_j\in\Omega\). Set
\(\delta_j=\operatorname{dist}(p_j,\partial\Omega)\) and let
\(\nu\) be the unit outer normal to \(\Omega\) at \(p\).

Set \(v=i\nu\). We first show that for any \(K\Subset D\),
\(\gamma_j(z)+t\delta_jv\in\Omega\) whenever \(z\in K\),
\(-1\le t\le1\) and \(j\) is sufficiently large.
For any unit vector \(\theta\), let
\[
 s_\theta(z)=\sup_{w\in\Omega}\operatorname{Re}
                    \langle w-z,\theta\rangle,
 \qquad \langle z,\theta\rangle=\sum_{k=1}^2 z_k\overline{\theta_k}.
\]
By the convexity of \(\Omega\), we have
\(\delta_j=\min_{|\theta|=1}s_\theta(p_j)\).

Choose a domain \(G\Subset D\) containing \(K\cup\{o\}\).
Since \(\gamma_j\to p\) uniformly on \(\overline G\), we have
\(\gamma_j(G)\subset\Omega\) for large \(j\). Applying Harnack's
inequality to the positive harmonic functions \(s_\theta\circ\gamma_j\)
on \(G\), we get a constant \(c_K>0\), independent of \(j\) and
\(\theta\), such that
\[
 s_\theta(\gamma_j(z))\ge c_Ks_\theta(p_j)\ge c_K\delta_j,
 \qquad z\in K,\quad |\theta|=1.
\]
As \(\operatorname{Re}\langle v,\nu\rangle=0\), there exists a
neighborhood of \(\nu\) in the unit sphere on which
\(|\operatorname{Re}\langle v,\theta\rangle|<c_K/2\).
On the complement of this neighborhood, \(s_\theta(p)\) has a
positive lower bound by the uniqueness of the supporting hyperplane.
As \(\gamma_j\to p\) uniformly on \(K\) and \(\delta_j\to0\),
in both cases we have, for \(z\in K\), \(|\theta|=1\) and
\(t\in[-1,1]\),
\[
 s_\theta(\gamma_j(z)+t\delta_jv)
   =s_\theta(\gamma_j(z))-t\delta_j\operatorname{Re}\langle v,\theta\rangle
   \ge \tfrac12 c_K\delta_j
\]
for all large \(j\). This proves the claim.

\Needspace{6\baselineskip}
Now fix \(0<t<1\). Taking \(K=\overline G\) in the above claim
for any domain \(G\Subset D\) containing \(o\), we can define
\[
 A_{j,\pm t}(z)=\gamma_j^{-1}
                   \bigl(\gamma_j(z)\pm t\delta_jv\bigr)
\]
on \(G\) for all sufficiently large \(j\). Applying the distance decreasing
property to \(A_{j,\pm t}:G\to D\) and to the disk
\(\zeta\mapsto p_j+\zeta\delta_jv\) in \(\Omega\), we have
\[
 k_D(o,A_{j,\pm t}(z))
 \le k_D(o,A_{j,\pm t}(o))+k_G(o,z)
 \le k_\Delta(0,t)+k_G(o,z),\quad z\in G.
\]
For any \(K\Subset G\), the above estimate puts both
\(A_{j,t}(K)\) and \(A_{j,-t}(K)\) in a fixed compact
\(k_D\)-ball. Letting \(G\) exhaust
\(D\) and taking a diagonal subsequence, we may assume that
\(A_{j,\pm t}\) converge uniformly on compact subsets of \(D\)
to holomorphic maps \(A_{\pm t}:D\to D\). On the above ball
the maps \(A_{j,\pm t}\) are also defined for large \(j\).
Hence, passing to the limit in
\(A_{j,\mp t}(A_{j,\pm t}(z))=z\), \(z\in K\), we get
\(A_{-t}\circ A_t=A_t\circ A_{-t}=\operatorname{id}_D\).

Suppose that \(A_t(o)=o\). Then \(A_{j,t}(o)\to o\).
Choose a unit vector \(\theta_j\) such that
\(s_{\theta_j}(p_j)=\delta_j\). Since
\(0\le s_{\theta_j}(p)\le\delta_j+|p_j-p|\to0\) and the
unit outer normal at \(p\) is unique, we have \(\theta_j\to\nu\).

Fix a ball \(B\Subset D\) centered at \(o\) and let
\[
 H_j(z)=1+\frac{\langle p_j-\gamma_j(z),\theta_j\rangle}{\delta_j}
\]
for \(z\in B\). Note that for large \(j\),
\(\operatorname{Re}H_j(z)=s_{\theta_j}(\gamma_j(z))/\delta_j>0\).
Since \(H_j(o)=1\) and \(H_j(A_{j,t}(o))=1-t\langle v,\theta_j\rangle\),
applying the Schwarz--Pick lemma to \(H_j:B\to\mathbb H\), where
\(\mathbb H\) is the right half-plane, we have
\[
 k_{\mathbb H}(1,1-t\langle v,\theta_j\rangle)
       \le k_B(o,A_{j,t}(o))\longrightarrow0.
\]
This contradicts \(\langle v,\theta_j\rangle\to i\). Hence
\(A_t(o)\ne o\). Since \(k_D(o,A_t(o))\le k_\Delta(0,t)\),
letting \(t\to0\) proves the assertion.
\end{proof}

\Needspace{10\baselineskip}
\begin{proof}[Proof of Theorem~\ref{thm:local}]
Suppose that \(D\cap U\) is convex for some open ball \(U\)
centered at a boundary point of \(D\). By
Lemmas~\ref{lem:regular-peak} and~\ref{lem:orbit-peak}, we can
choose \(p\in\partial D\cap U\) and \(\gamma_j\in\operatorname{Aut}(D)\)
satisfying the assumptions of Lemma~\ref{lem:translations}.
It follows that each point of \(D\) is an accumulation point of
its orbit, which contradicts Lemma~\ref{lem:isolated}.
\end{proof}

\begin{proof}[Proof of Corollary~\ref{cor:local}]
For \(d=2\), the assertion follows from Theorem~\ref{thm:local}.
For \(d\ge3\), Jia's theorem \cite[Theorem~1.1]{Jia} implies that
\(N\) is biholomorphic to a Teichm\"uller space of dimension \(d\).
The conclusion follows from \cite[Theorem~1]{KLPW}.
\end{proof}

\Needspace{6\baselineskip}
\vspace*{3mm}
\noindent\textbf{AI Disclosure.} During the preparation and revision of this manuscript, the authors
used OpenAI's ChatGPT for language editing and to improve the clarity
of the mathematical exposition. The authors have manually reviewed
and edited all AI-generated content and take full responsibility for
the accuracy, completeness, and originality of the entire manuscript.

\end{document}